\documentclass[11pt,american,preprint]{elsarticle}
\usepackage{mathrsfs}
\def\ps@pprintTitle{%
 \let\@oddhead\@empty
 \let\@evenhead\@empty
 \def\@oddfoot{\centerline{\thepage}}%
 \let\@evenfoot\@oddfoot}
\makeatother

\usepackage[margin=1in]{geometry}

\usepackage{xcolor}
\usepackage{lipsum}
\usepackage{bbm}
\usepackage{changepage}
\usepackage{centernot}

\usepackage[T1]{fontenc}
\usepackage[latin9]{luainputenc}
\usepackage{amsmath}
\usepackage{amsthm}
\usepackage{amssymb}
\usepackage{stmaryrd}
\usepackage{anyfontsize}
\usepackage{esint}
\usepackage{ulem}
\usepackage{nameref}
\usepackage{hyperref} 
\usepackage{cleveref} 

\usepackage[shortlabels]{enumitem}
\usepackage{chngcntr}

\usepackage{mathrsfs}

\newsavebox{\foobox}

\usepackage{comment}

\usepackage{graphicx,amssymb}

\usepackage{array}
\newcolumntype{M}[1]{>{\centering\arraybackslash}m{#1}}

\usepackage{bbm} 
\makeatletter
\numberwithin{equation}{section}
\theoremstyle{plain}
\newtheorem{thm}{\protect\theoremname}[section]

\theoremstyle{plain*}
\newtheorem*{thm*}{\protect\theoremname}

\theoremstyle{plain}
\newtheorem{lem}[thm]{\protect\lemmaname}
  
\theoremstyle{plain*}
\newtheorem*{lem*}{\protect\lemmaname}  
  
  \theoremstyle{plain}
  \newtheorem{prop}[thm]{\protect\propositionname}
  
    \theoremstyle{plain*}
  \newtheorem*{prop*}{\protect\propositionname}

\theoremstyle{remark}
\newtheorem{question}[thm]{Question}
\theoremstyle{remark*}
\newtheorem*{question*}{Question} 
\theoremstyle{remark}
\newtheorem{rem}[thm]{\protect\remarkname}
\theoremstyle{remark*}
\newtheorem*{rem*}{\protect\remarkname}
\theoremstyle{remark}

\newtheorem*{example*}{\protect\examplename}

\theoremstyle{plain}
\newtheorem{cor}[thm]{\protect\corollaryname}
\providecommand{\corollaryname}{Corollary}
  
\theoremstyle{definition}
\newtheorem{defn}[thm]{Definition}  
\makeatother

\theoremstyle{plain} 
\newcommand{\thistheoremname}{}
\newtheorem{genericthm}[thm]{\thistheoremname}

\newtheorem*{genericthm*}{\thistheoremname}
\newenvironment{namedthm*}[1]
  {\renewcommand{\thistheoremname}{#1}%
   \begin{genericthm*}}
  {\end{genericthm*}}

\makeatother

\usepackage{babel}
 \providecommand{\lemmaname}{Lemma}
  \providecommand{\propositionname}{Proposition}
  \providecommand{\remarkname}{Remark}
\providecommand{\theoremname}{Theorem}

\newcommand{\R}{\mathbb{R}}
\newcommand{\N}{\mathbb{N}}

\newcommand{\Z}{\mathbb{Z}}

\newcommand\precdot{\mathrel{\ooalign{$\prec$\cr
  \hidewidth\raise0ex\hbox{$\cdot\mkern0.5mu$}\cr}}}
\newcommand\preceqdot{\mathrel{\ooalign{$\preceq$\cr
  \hidewidth\raise0.225ex\hbox{$\cdot\mkern0.5mu$}\cr}}}

\usepackage{fancyhdr}

\title{Rigidity sequences with dense orbits}

\author[inst1]{Ioannis Kousek}
\ead{ioannis.kousek@warwick.ac.uk}

\author[inst1]{Vicente Saavedra-Araya}
\ead{vicente.saavedra-araya@warwick.ac.uk}

\author[inst1]{Rigoberto Zelada}
\ead{rigoberto.Zelada@warwick.ac.uk}

\address[inst1]{Mathematics Institute, University of Warwick, Coventry CV4 7AL, UK}

\newtheorem{theoremL}{Theorem}

\begin{document}

\nonumnote{All three authors were supported by EPSRC through Joel Moreira's
Frontier Research Guarantee grant, ref. EP/Y014030/1.}

\begin{abstract}
We show that for any increasing sequence $(m_k)_{k\in\N}$, the generic Lebesgue preserving automorphism $T:([0,1],\mathcal B,\mu)\rightarrow ([0,1],\mathcal B,\mu)$ is sequentially whirly along  a subsequence $(n_k)_{k\in\N}$ of $(m_k)_{k\in\N}$ meaning that  \textup{(i)} $T^{n_k}\to\text{Id}$, i.e., $T$ is rigid along $(n_k)_{k\in\N}$; and 
\textup{(ii)} in every
fully supported Polish model of $T$, almost every point has a dense orbit
along $(n_k)_{k\in\N}$. Assuming \textup{(i)}, condition \textup{(ii)} holds if and only if for every  $A,B,C,D\in\mathcal B$ with positive measure, one can find $n_k$ such that $\mu(A\cap T^{-n_k}B)>0$ and $\mu(C\cap T^{-n_k}D)>0$ (which on its own implies  weak mixing). We thereby establish that the seemingly incompatible rigid and weak mixing behaviors of the generic $T$ can be observed simultaneously along a single sequence.

We also show that whenever $T$ is sequentially whirly, there exists a common sequence along which each of the cartesian powers of $T$ is sequentially whirly. However, for the generic $T$ one can always find a sequence along which $T$ is sequentially whirly whereas  $T\times T$ is not. Moreover, our techniques connect with the notion of whirly near-actions and  allow us to show  that the product of whirly near-actions is whirly, solving a problem posed by  Glasner and Weiss. 
\end{abstract} 
\maketitle
\section{Introduction}
Let $\mathcal X=([0,1],\mathcal B,\mu)$ be the  probability space
where $\mathcal{B}$ is the Borel $\sigma$-algebra on $[0,1]$ and $\mu$ is the Lebesgue measure. We denote 
by  $\mathscr A$  the set of invertible measure preserving transformations $T:[0,1]\rightarrow [0,1]$ endowed with the weak topology (i.e., the topology on $\mathscr{A}$ defined by $T_n\rightarrow T$ if and only if for each $f\in L^2(\mu)$, $\|T_nf-Tf\|_{L^2}\rightarrow 0$). With this topology, $\mathscr A$ is a completely metrisable  topological group. We say that \textit{the generic measure preserving transformation} has a given property if the subset of $\mathscr A$ formed by the transformations having such a property contains a dense $G_{\delta}$ set. We remark 
 that every non-atomic standard probability space is isomorphic modulo null sets to $\mathcal X$ (see, for example, \cite[Theorem~17.41]{KechrisClassicDescriptiveSetTheory}) and, so,  one has that  every measure-preserving automorphism defined on a non-atomic standard Borel probability space may be viewed as a member of $\mathscr A$. 

The central topic of this work is the interaction between two apparently incompatible phenomena in ergodic theory: weak mixing and rigidity. A transformation $T\in\mathscr A$ is: 
\begin{enumerate}
    \item [-] weak mixing\footnote{We remark that the notion of weak mixing possesses many equivalent definitions. For instance, $T\in\mathscr A$ is weak mixing if and only if $T\times T$ is ergodic. See, for example, \cite{BerGor2005-WeakMixing} for other alternative definitions.} if and only if  there is an increasing sequence $(n_k)_{k\in\N}$ in $ \N$ such that $T$ is mixing along $(n_k)_{k\in\N}$, meaning that for any $A,B\in\mathcal B$,
    \begin{equation}\label{0.eq:WeakMixing}
        \lim_{k\rightarrow\infty}\mu(A\cap T^{-n_k}B)=\mu(A)\mu(B).
    \end{equation}
    \item [-]  rigid  if and only if there is an increasing sequence $(n_k)_{k\in\N}$ in $\N$ such that $T$ is rigid along $(n_k)_{k\in\N}$, meaning that  for any $A,B\in\mathcal B$,
    \begin{equation}\label{0.eq:rigid}
         \lim_{k\rightarrow\infty}\mu(A\cap T^{-n_k}B)=\mu(A\cap B).
    \end{equation}
\end{enumerate}
Interestingly, by a classical result of Halmos \cite{halmos1944generaMixingl} and a folklore modification to an argument of Rohlin \cite{rohlin1948generalNotMixing},  it is possible to show that the generic measure preserving transformation is both weak mixing and rigid. In other words, the generic $T\in\mathscr A$ is such that  for some sequences $(r_k)_{k\in\N}$ and $(m_k)_{k\in\N}$ in $\N$ and for any $A,B\in\mathcal B$,
\begin{equation}\label{0.rigid+wmSequences}
\lim_{k\rightarrow\infty}\mu(A\cap T^{-r_k}B)=\mu(A\cap B), \qquad
\lim_{k\rightarrow\infty}\mu(A\cap T^{-m_k}B)=\mu(A)\mu(B).
\end{equation} 
We remark that the sequences $(r_k)$ and $(m_k)$ in \eqref{0.rigid+wmSequences} must be different, so this result does not address whether both rigidity and weak mixing can be captured by a single sequence.

Nonetheless, a later result of St{\"e}pin \cite{stepin1987spectral} showed that, to some extent, the generic measure preserving transformation exhibits both mixing and rigid behaviors along a single sequence.  More precisely, St{\"e}pin proved that for any $\lambda\in [0,1]$, the generic $T\in\mathscr A$  is $\lambda$-mixing, meaning that for some sequence $(n_k)_{k\in\N}$ in $\N$ and any $A,B\in\mathcal B$,
\begin{equation}
    \lim_{k\rightarrow\infty}\mu(A\cap T^{-n_k}B)=(1-\lambda)\mu(A\cap B)+\lambda\mu(A)\mu(B).\label{0.eq:Stepin}
\end{equation}
 We remark that for any $\lambda\in (0,1]$, a $\lambda$-mixing transformation must be weak mixing (see \cite{stepin1987spectral}). 
 However,  the $\lambda$-mixing property on its own is not enough to guarantee rigidity as shown by Ryzhikov \cite{Ryzhikov}. For more on sequential rigidity, mixing, and $\lambda$-mixing, see \cite{BdJLRJournalVersion},\cite{delJuncoLemanczyk1992},\cite{Friedman1989},\cite{zelada2026}.
 
The preceding observations raise the following question:

\begin{question}\label{question 1}
    Can the weak mixing and rigid properties of the generic $T\in\mathscr A$ be observed \textit{simultaneously} along a \textit{single} sequence $(n_k)_{k\in\N}$ in $\N$? In other words, can the dynamical behaviour manifested by $T$ along the rigidity sequence $(n_k)_{k\in\N}$ also guarantee weak mixing?
\end{question}

As we show below, Question \ref{question 1} possesses an affirmative answer, bridging the seemingly irreconcilable difference between weak mixing and rigidity suggested by formulas \eqref{0.eq:WeakMixing} and \eqref{0.eq:rigid}. One of the key observations behind the reconciliation of these phenomena is the following consequence of Furstenberg's characterization of weak mixing.
\begin{prop}[Cf. {\cite[Theorem 4.31]{Fbook}}]
    Let $T\in\mathscr A$. $T$ is weak mixing if and only if there exists a sequence $(n_k)_{k\in\N}$ in $\Z$ with the property that for any $A,B,C,D\in\mathcal B$ with positive measure, there is $k\in\N$ such that
    \begin{equation}\label{0.eq:FurPositiveIntersection}
    \mu(A\cap T^{-n_k}B),\mu(C\cap T^{-n_k}D)>0.
    \end{equation}\label{0.prop:FurWM}
\end{prop}
\begin{rem*}
The sequence in Proposition \ref{0.prop:FurWM} 
can be different from that of the definition given
in \eqref{0.eq:WeakMixing}. 
\end{rem*}

\subsection{Sequentially whirly transformations}

Motivated by this characterization of weak mixing, we introduce the following notion.

\begin{defn}\label{definition seq whirly}
    Let $(n_k)_{k\in\N}$ be a sequence in $\Z$ and let $T\in\mathscr A$. We say that $T$ is \textit{sequentially whirly along $(n_k)_{k\in\N}$} if $T$ satisfies both conditions \eqref{0.eq:rigid} and  
\eqref{0.eq:FurPositiveIntersection} along $(n_k)_{k\in\N}$. Whenever such a sequence $(n_k)_{k\in\N}$ exists, we say that $T$ is sequentially whirly.  
\end{defn}
Note that when $T\in\mathscr A$ is whirly along the sequence $(n_k)_{k\in\N}$, for any disjoint sets $A,B\in\mathcal B$ with $\mu(A)>0$, we have $\lim_{k\rightarrow\infty}\mu(A\cap T^{-n_k}B)=0$, but for all $m\in\N$, $\mu(\bigcup_{k\geq m}T^{-n_k}A)=1$. However, as we explain in the proof of Theorem \ref{0.thm:BadSequence}, condition \eqref{0.eq:FurPositiveIntersection} on its own does not necessarily yield 
    $$
\mu\otimes \mu(\bigcup_{k\in\N}(T\times T)^{-n_k}(A\times C))= 1 
    $$
 for every pair of arbitrary sets $A,C\in\mathcal B$ with positive measure.    

 Now, we are in position to state our first result, answering affirmatively Question \ref{question 1}.  
\begin{theoremL}\label{0.MainResult}
    Let $(n_k)_{k\in\N}$ in $\Z$  be a strictly monotone sequence. The generic $T\in\mathscr A$ is sequentially whirly along a subsequence $(m_k)_{k\in\N}$ of $(n_k)_{k\in\N}$, i.e., $T$ is rigid along $(m_k)_{k\in\N}$ and for any $A,B,C,D\in\mathcal B$ with positive measure, there is a $k\in\N$ with 
    $$
\mu(A\cap T^{-m_k}B),\mu(C\cap T^{-m_k}D)>0.
    $$
\end{theoremL}
The next lemma collects various equivalent and 
useful characterizations of sequential whirliness. 
Notice 
that condition \eqref{0.eq:MainEquation} is 
strictly weaker than 
\eqref{0.eq:FurPositiveIntersection}. As a matter of fact, condition \eqref{0.eq:MainEquation} holds if and only if for any $A,B\in\mathcal B$ with positive measure, there is $k\in\N$ with $\mu(A\cap T^{-n_k}B)>0$ and, on its own, does not guarantee weak mixing (any ergodic $T\in\mathscr A$ along the  sequence $n_k=k$ satisfies \eqref{0.eq:MainEquation}).  Moreover, $(iii)$ provides a topological-theoretic 
characterization of sequential whirliness.

\begin{lem}\label{0.lem:CharSeqWhirly}
Let $T\in\mathscr A$ and let $(n_k)_{k\in\N}$ be a sequence in $\Z$. The following are equivalent:
\begin{enumerate}[(i)]
    \item $T$ is sequentially whirly along $(n_k)_{k\in\N}$.
    \item $T$ is rigid along the sequence $(n_k)_{k\in\N}$ and for any $A\in\mathcal B$ with $\mu(A)>0$ and any $m\in\N$,
    \begin{equation}\label{0.eq:MainEquation}
    \mu(\bigcup_{k\geq m}T^{-n_k}A)=1.    
    \end{equation}
    \item (Cf. Theorem 3 in \cite{HMS-LiYork-2015}) $T$ is rigid along the sequence $(n_k)_{k\in\N}$ and for any fully supported Polish topological model $\mathcal Y=(Y,\mathcal C,\nu,S)$\footnote{We say that $\mathcal Y$ is a Polish topological model of $\mathcal X$  if $\mathcal Y$ and  $\mathcal X$ are measure-theoretically isomorphic and for some metric $d$ on $Y$, $(Y,d)$ is a Polish space with $\mathcal C$ being the corresponding Borel $\sigma$-algebra.} of  $\mathcal X=([0,1],\mathcal B,\mu,T)$ one has that for $\nu$-a.e. $y\in Y$, $(S^{n_k}y)_{k\in\N}$ is dense in $Y$.\label{HMS-LiYork}
\end{enumerate}
\end{lem}
It is worth mentioning that item \ref{HMS-LiYork} in Lemma \ref{0.lem:CharSeqWhirly} implies that there is no topology $\tau\subseteq \mathcal B$ induced by a compact metric $d$ on $\tilde X=\bigcup_{A\in \tau} A$ with the following two properties: \begin{itemize}
    \item $\tau$ has at least one non-trivial element and for every non-empty $U\in\mathcal \tau$, $\mu(U)>0$, and 
    \item $\lim_{k\rightarrow\infty}T^{n_k}x=x$ $d$-uniformly for $x\in \tilde X$.
\end{itemize}
In particular, this observation and Theorem \ref{0.MainResult} show that passing to a subsequence in a result of Donoso and Shao \cite[Theorem 1.1]{donoso2015uniformly} is necessary.
\begin{cor}
    The generic $T\in\mathscr A$ has the property that for some $(n_k)_{k\in\N}$ in $\Z$, every fully supported Polish topological model of $T$ is rigid but not uniformly rigid along $(n_k)_{k\in\N}$.
\end{cor}
Note that, by definition,  a sequentially whirly transformation is rigid and weakly mixing. The following result shows that not every rigid, weakly mixing $T\in\mathscr A$ is sequentially whirly.
\begin{prop}\label{0.lem:Non-whirly}
    Let $T\in\mathscr A$ be a weakly mixing and rigid transformation. There is a weakly mixing and rigid $S\in\mathscr A$ such that $S\times T$ is rigid and weak mixing, but not sequentially whirly. (As we mentioned above, $S\times T$ may be viewed as a member of $\mathscr A$.)
\end{prop} 
We remark that, while for any sequentially whirly $T\in\mathscr A$, $T\times T$ is both rigid and weak mixing,  the transformation $S$ in Proposition \ref{0.lem:Non-whirly} can never equal $T$. 
As a matter of fact, any sequentially whirly $T\in\mathscr A$ is sequentially whirly of all orders (see below), meaning that for each $\ell\in\N$, the map 
$$\prod_{j=1}^\ell T=\underbrace{T\times\cdots\times T}_{\ell\text{ times.}}$$ (viewed as a member of $\mathscr A$) is sequentially whirly.

The next two results establish that:
 \begin{itemize}   
 \item while $T\in\mathscr A$ is sequentially whirly if and only if $T\times T$ also is, $T$ and $T\times T$ may not be sequentially  whirly along  the same sequences and 
    \item the generic whirly transformation $T\in\mathscr A$ has the property that for some sequence $(n_k)_{k\in\N}$ in $\Z$ each of its cartesian powers is whirly along $(n_k)_{k\in\N}$.
    \end{itemize}
\begin{theoremL}\label{0.thm:BadSequence}
    Let $(n_k)_{k\in\N}$ be an increasing sequence in $\N$. The generic $T\in\mathscr A$ is sequentially whirly along a subsequence $(m_k)_{k\in\N}$ of $(n_k)_{k\in\N}$ with the additional property that $T\times T$ is not sequentially whirly along $(m_k)_{k\in\N}$.
\end{theoremL}
\begin{theoremL}\label{generic whirly of all orders}
    Let $(n_k)_{k\in\N}$ be an increasing sequence in $\N$. The generic $T\in\mathscr A$ is such that for some subsequence $(m_k)_{k\in\N}$ of $(n_k)_{k\in\N}$, $T$ is sequentially whirly of all orders along $(m_k)_{k\in\N}$. 
\end{theoremL}
We remark that concrete instances  of transformations $T\in\mathscr A$ and sequences $(n_k)_{k\in\N}$ in $\N$ along which every cartesian power of $T$ is sequentially whirly have already been obtained in the literature while dealing with different topics. For example, \cite[Theorem 2.1]{Griesmer2019} provides the existence of a weakly mixing $T\in\mathscr A$ which is rigid along a measure-expansive sequence $(n_k)_{k\in\N}$ (that is, every translate of the set $\{n_k\,|\,k\in\N\}$ is a set of measurable recurrence).
It is not hard to check that any such transformation $T$ is sequentially whirly of all orders along such a sequence $(n_k)_{k\in\N}$. 
Interestingly, while a measure-expansive sequence is ``arithmetically large'' (for instance, if $(n_k)_{k\in\N}$ is measure-expansive, one must have that for every $M,N\in\N$ there is a $k\in\N$ for which the equation $n_k\equiv M\mod N$ holds), Theorem \ref{generic whirly of all orders} establishes that a whirly transformation $T$ may be whirly of all orders along a subsequence of an arbitrary monotone sequence. Note that, in contrast, Theorem \ref{0.thm:BadSequence} shows that not every sequence along which $T$ is whirly can possess this property.

\subsection{Whirly near-actions of a Polish group}

Our choice of the terminology sequentially whirly was influenced by the related concept of \textit{whirliness} introduced in \cite{Glasner_Tsirelson_Weiss},  where Glasner, Tsirelson, and Weiss established various results related with 
the spatial realization of near measure preserving actions of Polish groups. As we explain below, the notion of sequential whirliness is useful not only for dealing with powers of a transformation, but also with genuine Polish group actions. For instance, this viewpoint allows us to resolve \cite[Problem 1]{Glasner_Weiss}, by showing that the product of whirly near actions is whirly.\footnote{
An alternative proof of this fact was obtained in 
an AI-generated paper \cite{Whirlyhexagon}. Our 
proof was independently obtained via a different 
method before the publication of 
\cite{Whirlyhexagon}.}

More precisely, let $G$ be a Polish group with identity element $e$ and let $(X,\mathcal X,\mu)$ be a non-atomic standard Borel space with probability measure $\mu$. By a near action of $G$ on $(X,\mathcal X,\mu)$ we mean a Borel map $$T:G\times X\to X, \quad (g,x)\mapsto T_gx,$$ with the following properties: (1) $T_ex=x$ for $\mu$-a.e. $x$, (2) For any pair $g,h\in G$, $T_{gh}x=T_g(T_hx)$ for $\mu$-a.e. $x$ (note that this set of $x$'s depends on $g$ and $h$), (3) $T_g$ preserves $\mu$. Equivalently, due to a result of Pettis \cite{MR38358}, $T$ is a near-action of $G$ on $(X,\mathcal X,\mu)$ if and only if the map $g\mapsto T_g\in \mathscr A$ is a continuous homomorphism.

A near-action $(T_g)_{g\in G}$ of a Polish group $G$ on  $(X,\mathcal X,\mu)$ is called whirly if for any $A,B\in\mathcal X$ with $\mu(A),\mu(B)>0$ and  every neighborhood $U\subseteq G$ of $e$, there is a $g\in U$ with $\mu(A\cap T_{g^{-1}}B)>0$. We say that $(T_g)_{g\in G}$ is sequentially whirly along $(g_k)_{k\in\N}$ in $G$  if $g_k\to e$ and for any  $A,B\in\mathcal X$ with $\mu(A),\mu(B)>0$ and any $m\in\N$, one has that for some $k\geq m$, $\mu(A\cap T_{g_k^{-1}} B)>0$. Clearly, any sequentially whirly near $G$-action must always be whirly. In Section \ref{WhirlyEquivSW} we prove that a near $G$-action is whirly if and only if it is sequentially whirly.
\begin{theoremL}\label{0.thm:WrlyIFFSeqWrly}
    Let $G$ be a Polish group, let $\Gamma$ be a countable dense subset of $G$, and let $(T_g)_{g\in G}$ be a near $G$-action. Then, $(T_g)_{g\in G}$ is whirly if and only if it is sequentially whirly along a sequence $(g_k)_{k\in\N}$ in $\Gamma$.  
\end{theoremL}
With the help of Theorem \ref{0.thm:WrlyIFFSeqWrly}, we can prove the following result concerning the product of whirly near actions. In particular, this provides an affirmative answer to a question posed by Glasner and Weiss (see Problem 1 in \cite{Glasner_Weiss}). In fact, our result extends to products of countably many whirly near-actions. We prove Theorem \ref{0.thm:WhirlyOfAllOrders} and establish this extension in Section \ref{section:Product_is_whirly}.
%
\begin{theoremL}\label{0.thm:WhirlyOfAllOrders}
     Let $G$ be a Polish group, let $\Gamma$ be a dense countable subgroup of $G$, and let $(T^{(i)}_g)_{g\in G}$ be a whirly $G$-near action for every $i\in\N$. Then there is a sequence $(g_k)_{k\in\N}$ in $\Gamma$ along which the  infinite product system 
     $$
\Big(\prod_{j=1}^\infty X,\bigotimes_{j=1}^\infty\mathcal X, \bigotimes_{j=1}^\infty\mu,(\prod_{i=1}^\infty T^{(i)}_g)_{g\in G}\Big)
     $$
     is sequentially whirly. In particular, the product of whirly $G$-near actions is whirly.
\end{theoremL}
\begin{rem}
    We remark that, by the continuity of near group actions,  the group $\Gamma<G$ in the statement of Theorem \ref{0.thm:WhirlyOfAllOrders} can be replaced by a countable dense subset of $G$. However, our proof of Theorem \ref{0.thm:WhirlyOfAllOrders} in Section \ref{section:Product_is_whirly} makes use of expressions of the form
    \begin{equation}\label{RamseySums}
    g_{k_\ell}\cdots g_{k_1},\,\ell\in\N\text{ and }k_1<\cdots<k_\ell,
    \end{equation}
where $(g_k)_{k\in\N}$ is a sequence in $\Gamma$ along which each of $(T_g^{(i)})_{g\in G}$, $i\in\N$, is whirly, making it natural to additionally  assume that $\Gamma$ is  a subgroup. For other instances where expressions of the form \eqref{RamseySums} are instrumental to obtain higher order mixing/disjointness properties see \cite{BerZel-UVResultsOfAllOrders} and Section 7 in \cite{FMZ2026MixingParreau}.
\end{rem}
\begin{cor}\label{prop:intro}
    Let $T\in \mathscr A$ be sequentially whirly. Then, there is a sequence $(n_k)_{k\in\N}$ in $\Z$ along which  $T$ is sequentially whirly of all orders.
\end{cor}

The structure of this paper is as follows: In Section 2 we prove  Lemma \ref{0.lem:CharSeqWhirly}, and we study the genericity of being sequentially whirly, proving Theorems \ref{0.MainResult}, \ref{0.thm:BadSequence} and \ref{generic whirly of all orders}. We show Proposition \ref{0.lem:Non-whirly} in Section 3. In Section 4 we prove the equivalence between whirliness and sequential whirliness for near-actions of Polish groups (Theorem \ref{0.thm:WrlyIFFSeqWrly}). Finally, in Section 5 we prove that the product of a countable collection of whirly near-actions is whirly (Theorem \ref{0.thm:WhirlyOfAllOrders}).

{\bf AI disclosure:} We used ChatGPT-6.2 Astra to find references and proofread the manuscript. In addition, ChatGPT-6 Astra produced the initial proof of  the equivalence between whirliness and sequential whirliness (Corollary \ref{whirly is sequential for T}). Building on the ideas in that proof, we rewrote the argument and extended
it in Section~4 to countable families of near-actions of a single Polish group.\\
During the summer of 2026, we also employed earlier versions of ChatGPT to check the proofs of primitive versions of Theorems \ref{0.MainResult}, \ref{0.thm:BadSequence}, and \ref{generic whirly of all orders} and to explore potential connections between sequential whirliness and appropriate versions of Li-Yorke chaos.  During these interactions, ChatGPT provided useful conceptual simplifications and pointed us to relevant results in the literature. 
The ideas and concepts that AI brought to our attention during this process motivated our independent formulation and proof of Lemma \ref{0.lem:CharSeqWhirly}.

\section{The generic transformation is sequentially whirly of all orders}    

In this section, we prove Theorems~\ref{0.MainResult}, \ref{0.thm:BadSequence}, and \ref{generic whirly of all orders}. Although the latter two include the first as a special case, the proof of Theorem~\ref{0.MainResult} illustrates the main ideas behind these type of claims while avoiding some of the technicalities required for the more general statements.

We will begin with some auxiliary preliminaries, but before that we present the proof of Lemma \ref{0.lem:CharSeqWhirly}, and note that it is indeed the property in item $(ii)$ that we will use to check that a transformation is sequentially whirly throughout this section.
\begin{proof}[Proof of Lemma \ref{0.lem:CharSeqWhirly}]
To see that $(i)$ implies $(ii)$, let $m\in\N$ and $A,B$ be sets with positive measure. Since the space is atomless, we can find $A'\subseteq A$ such that $0<\mu(A')<\mu(B)/m$. Since $T$ is sequentially whirly along $(n_k)_{k\in\N}$ there is $k\geq m$ such that 
$$0<\mu\Big((B\setminus \cup_{j<m}T^{-n_j}A')\cap T^{-n_k}A'\Big)\leq \mu(B\cap T^{-n_k}A).$$
For the 
converse, we first show that $T$ has continuous 
spectrum, that is, it admits no non-trivial 
eigenfunctions. To this end, suppose 
$f\in L^2(\mu)$ and 
$\lambda\in \mathbb{S}^{1}$ are 
such that $Tf=\lambda f$ in $L^2(\mu)$. Then, 
by rigidity along $(n_k)$, we have that
$$\lambda^{n_k}f=T^{n_k}f\xrightarrow{k\to \infty} f,$$ 
in $L^2(\mu)$. In particular, $\lambda^{n_k}\xrightarrow{k\to \infty} 1$. 
Now, let $\mathcal I$ be an open subset of  $\mathbb C$ with $\mu(f^{-1}(\mathcal I))>0$. It follows that 
    $$
1=\lim_{\ell\rightarrow\infty}\mu(\bigcup_{k\geq \ell}T^{-n_k}(f^{-1}(\mathcal I)))=\lim_{\ell\rightarrow\infty}\mu(\bigcup_{k\geq \ell}f^{-1}(\lambda^{-n_k}\mathcal I))\leq\mu(f^{-1}(\text{cl}(\mathcal I))).
    $$
    Since $\mathcal I$ can be taken to have  arbitrarily small diameter, we have that there is an $x\in \mathbb C$ for which $\mu(f^{-1}(\{x\}))=1$, which proves that $f$ is constant. Indeed, choosing a nested subsequence $(\mathcal{I}_n)_{n\in \N}$, of open subsets of $\mathcal{I}_1:=\mathcal{I}$ with $\text{diam}(\mathcal I_n)\to 0$, it follows that $\bigcap_{n=1}^{\infty} \text{cl}(\mathcal{I}_n)$ is a singleton.
This shows that $T$ is weakly mixing. To conclude, given $A,B,C,D$ with positive measure, we find by Proposition \ref{0.prop:FurWM}, some $m\in \N$ for which 
$$\mu(A\cap T^{-m}C)>0\ \text{and}\ \mu(B\cap T^{-m}D)>0.$$
Applying \eqref{0.eq:MainEquation} once again we find $n_k$ such that 
$$\mu((A\cap T^{-m}C)\cap T^{-n_k}(B\cap T^{-m}D))>0$$
and $(i)$ follows.

To see that $(ii)$ implies $(iii)$, take some 
fully supported Polish model $(Y,\nu,S)$.
Suppose $\mathcal{U}=\{U_t: t\in \N\}$ is a countable basis for the topology and let $(n_k)_{k\in \N}$ be a sequence satisfying \eqref{0.eq:MainEquation}. Observe that for each $t\in \N$, any $x\in \bigcap_{N=1}^\infty\bigcup_{k=N}^\infty S^{-n_k}U_t$ is such that $S^{n_k}x\in U_t$ infinitely often. Now, we also see that 
$$\nu \left( \bigcap_{t=1}^{\infty}\bigcap_{N=1}^\infty\bigcup_{k=N}^\infty S^{-n_k}U_t \right)=1.$$
Since $\mathcal{U}$ is a basis for the topology, the result follows.

That $(iii)$ implies $(ii)$ follows from the fact 
that any   $E\in \mathcal{B}$ with $\mu(E)>0$ can be 
represented as a clopen set in some fully supported
Polish model (see, for instance,  \cite[Theorem 13.1]{KechrisClassicDescriptiveSetTheory}).
\end{proof}

\subsection{Preliminaries}
To simplify some of the arguments, we work instead with $\{0,1\}^{\N}$, equipped with its Borel $\sigma$-algebra, again denoted by $\mathcal B$, and the uniform Bernoulli product measure, again denoted by $\mu$. This change of setting is justified because this probability space is isomorphic, modulo null sets, to $[0,1]$ equipped with Lebesgue measure.

The weak topology on the space $\mathscr A=\text{Aut}(\{0,1\}^{\N},\mathcal{B},\mu)$ is metrisable via the metric $\partial: \mathscr A\times \mathscr A\to [0,\infty)$ defined by
$$\partial(T,S):=\sum_{\ell \in \N} \frac{1}{2^{\ell^2+\ell}}\sum_{C\in C_{\ell}}\mu(T^{-1}C \triangle S^{-1}C),$$
where $C_{\ell}$ is the set of all cylinder 
sets  determined by the first $\ell^2$ coordinates in $\{0,1\}^{\N}$, 
namely the $2^{\ell^2}$ distinct sets of the form $C=\{\omega\in \{0,1\}^{\N}|\ \,\forall n\in\{1,...,\ell^2\},\,\omega(n)=a_n\}$, where $a_1,\ldots,a_{\ell^2}\in \{0,1\}$. Usually the metric is defined by summing instead over all cylinders of length $\ell$, for each $\ell\in \N$, but this definition will be more convenient for us.

With this topology, a sequence $(T_k)_{k\in \N}$ in $\mathscr A$ converges to $T\in \mathscr A$ if and only if it converges with respect to the weak operator topology on $L^2(\mu)$, which in turn is equivalent to convergence in the strong operator topology on $L^2(\mu)$.

Before presenting the proof of Theorem \ref{0.MainResult} we introduce some basic notation that will be useful. Let $(n_k)_{k\in\N}$ be the increasing sequence that appears in the statement of the theorem, which we fix for the rest of this section.

For every $\ell\in\N$, we will let $\vec \xi_1,...,\vec \xi_{2^\ell}$ be a list of the elements of $\{0,1\}^\ell$. For each $N\in\N$, we define 
    $
\pi_{N}:\{0,1\}^\N\rightarrow\{0,1\}^\N
    $ via 
    $$ [\pi_{N}\omega](n)=
\begin{cases}
   \omega(n)\text{ if }n\leq N^2,\\
   \omega(n+2N+1)\text{ if }n>N^2,
\end{cases}
    $$
for every $n\in\N$. In other words, $\pi_N$ 
``forgets'' the coordinates 
$N^2+1$,...,$(N+1)^2$.

For each $N\in\N$ and each 
tuple $\vec \xi:=(\xi_1,...,\xi_{2N+1})\in\{0,1\}^{2N+1}$ omitting the dependence on $N$ as it will be clear from context, we set 
$$
E_{\vec \xi}:=\Big\{\omega\in\{0,1\}^\N\,|\,\forall n\in\{N^2+1,...,(N+1)^2\},\,\omega(n)=\xi_{n-N^2}\Big\}.
$$
Also, for any $\vec a:=(a_1,...,a_{N^2})\in \{0,1\}^{N^2}$, we will let 
$$
A_{\vec a}:=\Big\{\omega\in\{0,1\}^\N\,|\,\forall n\in\{1,...,N^2\},\,\omega(n)=a_{n}\Big\}.
$$
For convenience, we also let $\{0,1\}^{\leq N^2}=\bigcup_{n=1}^N \{0,1\}^{n^2}$.
We remark that the definitions of 
$E_{\vec \xi}$ and $A_{\vec a}$ depend 
implicitly on the dimensions of $\vec \xi$ and
$\vec a$, respectively. Note that 
$\pi_N(A_{\vec a})=A_{\vec a}$ and that both 
sets $E_{\vec \xi}$ and $A_{\vec a}$ are 
$\mathcal{B}$-measurable. Moreover, 
$E_{\vec \xi}$ and $A_{\vec a}$ are 
independent events, and so 
$$\mu(E_{\vec \xi} \cap A_{\vec a})=
\mu(E_{\vec \xi}) \mu(A_{\vec a})=\frac{1}{2^{2N+1}}\frac{1}{2^{N^2}}=\frac{1}{2^{(N+1)^2}}.$$

We also want to define some convenient families of transformations, which serve as the combinatorial input of the construction to follow.
For any $N\in\N$ we can pick subsequences $(m_k^{(\vec \xi)})_{k\in\N}$ of $(n_k)_{k\in\N}$, with $\vec \xi\in\{0,1\}^{2N+1}$, with the property that for any integers $a_{\vec \xi}\in\Z$, $\vec \xi\in\{0,1\}^{2N+1}$, not all zero, one has that 
$$
\lim_{k\rightarrow\infty}|\sum_{\vec \xi\in\{0,1\}^{2N+1}}a_{\vec \xi}m_k^{(\vec \xi)}|=\infty.
$$
Borrowing terminology from \cite{zelada2023GaussianETDS}, the sequences $(m_k^{(\vec \xi)})_{k\in\N}$ are asymptotically independent. Therefore, by \cite[Theorem 1.6]{zelada2023GaussianETDS}, one can find an increasing sequence $(s_k)_{k\in\N}$ in $\N$ with the property that for every   $\vec \eta\in\{0,1\}^{2N+1}$  there exists a weakly mixing transformation
$T_{\vec \eta}\in\mathscr A$ such that for every  $\vec \xi\in\{0,1\}^{2N+1}$ and every $A,B\in\mathcal B$,
\begin{equation}\label{choice of wm transformations}
\lim_{k\rightarrow\infty}\mu(A\cap T_{\vec \eta}^{-m_{s_k}^{(\vec \xi)}}B)=\begin{cases}
    \mu(A)\mu(B),\text{ if }\vec \eta=\vec \xi,\\
    \mu(A\cap B)\text{ if }\vec \eta\neq \vec \xi.
\end{cases}
\end{equation}
To be precise, \cite[Theorem 1.6]{zelada2023GaussianETDS} gives a weakly mixing transformation $T_{\vec \eta}$ for each $\vec \eta \in \{0,1\}^{2^{2N+1}}$, but we only consider its conclusion along the basic vectors $\vec \eta_{\vec \xi}=\{0,0,\ldots,0,0,1,0,0,\ldots,0,0\}$ with $1$ at the coordinate corresponding to $\vec \xi$, and then identify $\vec \eta_{\vec \xi}$ with $\vec \xi$, a vector in $\{0,1\}^{2N+1}.$

To keep notation simple, we will assume without loss of generality that $s_k=k$ for each $k\in\N$.

\subsection{Proof of Theorem \ref{0.MainResult}}

For $L,M,N\in\N$ fixed, we define the set 
\begin{equation}\label{h}
\begin{split}
    \mathcal O_{L,M,N}:&=\Bigg\{T\in\mathscr A\,|\,\forall \vec \xi\in\{0,1\}^{2N+1}\ \exists k(\vec \xi) \in\N\cap [M,\infty)\ \forall \vec a,\vec b\in\{0,1\}^{\leq N^2},\,\\
&\mu\Big((A_{\vec a}\cap E_{\vec \xi})\cap T^{-n_{k(\vec \xi)}}(A_{\vec b}\cap E_{\vec \xi})\Big)>\frac{L-1}{L}\frac{\mu(A_{\vec a}\cap E_{\vec \xi})\mu(A_{\vec b}\cap E_{\vec \xi})}{\mu(E_{\vec \xi})}, \quad\text{and }\\
&\Big|\mu\Big((A_{\vec a}\cap E_{\vec \xi}^c)\cap T^{-n_{k(\vec \xi)}}(A_{\vec b}\cap E_{\vec \xi}^c)\Big)-\mu(A_{\vec a}\cap A_{\vec b}\cap E_{\vec \xi}^c)\Big|<\frac{\mu(A_{\vec a}\cap E_{\vec \xi}^c)\mu(A_{\vec b}\cap E_{\vec \xi}^c)}{L} \Bigg\}
\end{split}
\end{equation}
Note that $\mathcal O_{L,M,N}$ is open in the topology of $\mathscr A$.

The proof of our main result proceeds in two steps. First, we show that for each $L,M\in\N$, $\mathcal O_{L,M}:=\bigcup_{N=M}^\infty\mathcal O_{L,M,N}$ is dense. This is the content of Lemma \ref{lem:dense_G-delta} and in order to prove this, we will show that for any $T_0\in \mathscr A$ and any open neighbourhood $U$ of $T_0$, one has $U\cap \mathcal O_{L,M}\neq \emptyset$. The second step consists of proving that any transformation in the dense $G_\delta$ set $\mathcal{O}:=\bigcap_{L,M\in \N} \mathcal O_{L,M}$ satisfies the conclusion of the statement of Theorem \ref{0.MainResult}.

\begin{lem}\label{lem:dense_G-delta}
For each $L,M\in\N$, the set $\mathcal O_{L,M}:=\bigcup_{N=M}^\infty\mathcal O_{L,M,N}$ is dense in the topology of $\mathscr {A}$.    
\end{lem}

\begin{proof}
Fix $L,M\in \N$ and $T_0\in \mathscr A$. Let $U$ be an open neighbourhood of $T_0$ in the topology of $\mathscr A$. Considering the metric $\partial$ on $\mathscr A$, there is $\epsilon>0$ such that $B_\partial(T_0,\epsilon)\subseteq U$. Therefore, it is enough to show the existence of $N\geq M$ such that $\mathcal O_{L,M,N}\cap B_\partial(T_0,\epsilon) \neq \varnothing$.

We say that $R\in \mathscr A$ only permutes the first $K$ coordinates if for any $\omega,\omega'\in\{0,1\}^\N$ $R\omega(n)=\omega(n)$ for every $n>K$
and whenever $\omega(j)=\omega'(j)$ for $j\in\{1,...,K\}$, one has $R\omega(j)=R\omega'(j)$  for $j\in\{1,...,K\}$ (so, in other words, $R$ permutes the cylinder sets defined by the first $K$ coordinates by only modifying the first $K$ coordinates). By  Halmos's weak 
approximation theorem \cite[p. 65]{halmosBooklectures}, the set of transformations which permute only a finite number of coordinates is dense in $\mathscr A$. Hence, we can choose $N\geq M$  such that $R$ only permutes the first $N^2$ coordinates and $\partial (T_0,R)<\epsilon/4$. Moreover, we can assume $N$ is large enough so that \begin{equation}\label{thmA:choose_N} 
2^{-N}
<\epsilon/2.
\end{equation}

For such an $N$ and any $\vec \eta\in \{0,1\}^{2N+1}$, we consider the weakly mixing transformations  $T_{\vec \eta}$ obtained in (\ref{choice of wm transformations}).  In particular, each $T_{\vec \eta}$ is aperiodic, and thus Halmos's conjugacy lemma \cite[p. 77]{halmosBooklectures} implies that the set $$\{ST_{\vec \eta}S^{-1}: S\in \mathscr A\}$$ is dense in $\mathscr A$. Noticing that the limiting property of \eqref{choice of wm transformations} holds for a transformation $T\in \mathscr A$ if and only if it holds for $S T S^{-1}$ whenever $S\in \mathscr A$,  we may replace each $T_{\vec\eta}$ by a conjugate and assume without loss of generality that, for $\delta=2^{-2N-3}\epsilon$,  $$\Big\{T_{\vec \eta}\,|\,\vec \eta \in\{0,1\}^{2N+1}\Big\}\subset B_{\partial}(R,\delta).$$

For each $\vec \eta\in\{0,1\}^{2N+1}$, we consider the restriction of $\pi_N$ on $E_{\vec \eta}$, namely the map $\pi_{N,\vec \eta}: E_{\vec \eta}\rightarrow \{0,1\}^\N$ defined by $\pi_{N,\vec \eta}(\omega)=\pi_N(\omega)$ and observe that $\pi_{N,\vec \eta}$ is a bimeasurable bijection. Next, we define the map $T_{N}:\{0,1\}^\N\rightarrow\{0,1\}^\N$ by 
$$
T_{N}\omega=
    \pi_{N,\vec \eta}^{-1}T_{\vec \eta}(\pi_{N,\vec \eta}\omega),\,\text{ whenever }\omega\in E_{\vec \eta}.
$$
So, in particular, $T_N^{-1}E_{\vec \eta}=E_{\vec \eta}$ for every $\vec \eta\in\{0,1\}^{2N+1}$. It follows that for every $\vec \eta\in\{0,1\}^{2N+1}$, and every $\vec a,\vec b\in\{0,1\}^{\leq N^2}$, 
\begin{align*}
\lim_{k\rightarrow\infty}\mu((A_{\vec a}\cap E_{\vec \eta})\cap T^{-m_k^{(\vec \eta)}}_{N}(A_{\vec b}\cap E_{\vec \eta}))&=\lim_{k\rightarrow\infty}\mu(\pi^{-1}_{N,\vec \eta}A_{\vec a}\cap \pi^{-1}_{N,\vec \eta}(T^{-m_k^{(\vec \eta)}}_{\vec \eta}A_{\vec b}))\\
&=\lim_{k\rightarrow\infty}\mu(\pi^{-1}_{N,\vec \eta}(A_{\vec a}\cap T^{-m_k^{(\vec \eta)}}_{\vec \eta}A_{\vec b}))\\
&=\lim_{k\rightarrow\infty}\mu(E_{\vec \eta})\mu(A_{\vec a}\cap T^{-m_k^{(\vec \eta)}}_{\vec \eta}A_{\vec b})\\
&=\mu(E_{\vec \eta})\mu(A_{\vec a})\mu(A_{\vec b})=
\frac{\mu(A_{\vec a}\cap E_{\vec \eta})\mu(A_{\vec b}\cap E_{\vec \eta})}{\mu(E_{\vec \eta})},
\end{align*}
where in the first equality (and likewise the third one) have used that $\pi_{N,\vec \eta}^{-1}(A_{\vec a})=A_{\vec a} \cap E_{\vec \eta}$ and $\pi_{N,\vec \eta}^{-1}(A_{\vec b})=A_{\vec b} \cap E_{\vec \eta}$.
By a similar argument, we have that 
$$
\lim_{k\rightarrow\infty}\mu((A_{\vec a}\cap E_{\vec \eta}^c)\cap T^{-m_k^{(\vec \eta)}}_{N}(A_{\vec b}\cap E_{\vec \eta}^c))=\mu(A_{\vec a}\cap A_{\vec b}\cap E_{\vec \eta}^c).
$$
Hence, $T_N\in\mathcal O_{L,M,N}$. To conclude the result, it remains to show that $T_N\in B_\partial(T_0,\epsilon)\subset U$.

Since $R\in\mathscr A$ only permutes the first $N^2$ coordinates,  for any $\vec a\in \{0,1\}^{\leq N^2}$ we have that 
\begin{multline*}
    \mu(R^{-1}A_{\vec a}\triangle T_N^{-1}A_{\vec a})=\sum_{\vec \xi\in\{0,1\}^{2N+1}}\mu((E_{\vec \xi}\cap R^{-1}A_{\vec a})\triangle (E_{\vec \xi}\cap T^{-1}_{N}A_{\vec a}))\\
    =\sum_{\vec \xi\in\{0,1\}^{2N+1}}\mu(\pi^{-1}_{N,\vec \xi}( R^{-1}A_{\vec a})\triangle \pi^{-1}_{N,\vec \xi} (T^{-1}_{\vec \xi}A_{\vec a}))=\frac{1}{2^{2N+1}}\sum_{\vec \xi\in\{0,1\}^{2N+1}}\mu( R^{-1}A_{\vec a}\triangle T^{-1}_{\vec \xi}A_{\vec a}).
\end{multline*}
Thus, the triangle inequality yields
\begin{equation}\label{1.eq:ClosenessByPeriodicApproximation}
\mu(T_0^{-1}A_{\vec a}\triangle T_N^{-1}A_{\vec a})\leq \mu(T_0^{-1}A_{\vec a}\triangle R^{-1}A_{\vec a})+\frac{1}{2^{2N+1}}\sum_{\vec \xi\in\{0,1\}^{2N+1}}\mu( R^{-1}A_{\vec a}\triangle T^{-1}_{\vec \xi}A_{\vec a}).
\end{equation}
 Summing up, we obtain that 
\begin{equation}
    \begin{split}
         &\sum_{k=1}^{N} \frac{1}{2^{k^2+k}} \sum_{\vec a\in \{0,1\}^{k^2}} \mu(T_0^{-1}A_{\vec a}\triangle T_N^{-1}A_{\vec a})\\
         &\leq \partial(T_0,R)+ \sum_{k=1}^{N} \frac{1}{2^{k^2+k}} \sum_{\vec a\in \{0,1\}^{k^2}} \frac{1}{2^{2N+1}}\sum_{\vec \xi\in\{0,1\}^{2N+1}}\mu( R^{-1}A_{\vec a}\triangle T^{-1}_{\vec \xi}A_{\vec a})\\
         &\leq \partial(T_0,R)+ \frac{1}{2^{2N+1}}\sum_{\vec \xi\in\{0,1\}^{2N+1}}\partial(T_{\vec \xi},R)\\
         &<\epsilon/4+2^{2N+1}\delta=\varepsilon/2.
    \end{split}
\end{equation}
Combining this with the choice of $N$ in (\ref{thmA:choose_N}), we conclude that $\partial(T_0,T_N)<\epsilon$, finishing the proof.
\end{proof}

We are now ready to prove Theorem \ref{0.MainResult}.

\begin{proof}[Proof of Theorem \ref{0.MainResult}] Observe that, by our previous observation and Lemma \ref{lem:dense_G-delta}, $\mathcal O:=\bigcap_{L,M\in\N}\mathcal O_{L,M}$ is a dense $G_\delta$ set. Thus, all that remains to be shown is  that any $T\in \mathcal O$  is sequentially whirly along a subsequence of $(n_k)_{k\in\N}$.

First note that if $T\in\mathcal O$, one can find a subsequence $(m_k)_{k\in\N}$ of $(n_k)_{k\in\N}$, an increasing sequence $(N_k)_{k\in\N}$ in $\N$, a bijection $\sigma:\N\rightarrow \bigcup_{k\in\N} \{0,1\}^{2N_k+1}$, and a non-decreasing surjective map $\tau:\N\rightarrow \N$  with the following properties:
\begin{enumerate}[(i)]
    \item For each $k\in\N$, $$\sigma\Big(\Big\{\sum_{j=1}^{k-1}2^{2N_j+1}+1,...,\sum_{j=1}^{k}2^{2N_j+1}\Big\}\Big)=\{0,1\}^{2N_k+1}.$$
    (By an abuse of notation, we will assume that $\sigma(\{1,...,2^{2N_1+1}\})=\{0,1\}^{2N_1+1}$.)
    \item For every $t\in\N$, every $\vec a,\vec b\in \{0,1\}^{\leq N_t^2}$, and every $k\in \{\sum_{j=1}^{t-1}2^{2N_j+1}+1,...,\sum_{j=1}^{t}2^{2N_j+1}\}$,
\begin{equation}\label{eq:MixingPortion}
\mu\Big((A_{\vec a}\cap E_{\sigma(k)})\cap T^{-m_{\tau(k)}}(A_{\vec b}\cap E_{\sigma(k)})\Big)>\frac{t-1}{t}\frac{\mu(A_{\vec a}\cap E_{\sigma(k)})\mu(A_{\vec b}\cap E_{\sigma(k)})}{\mu(E_{\sigma(k)})}
\end{equation}
and
\begin{equation}\label{eq:RigidPortion}
\Big|\mu((A_{\vec a}\cap E_{\sigma(k)}^c)\cap T^{-m_{\tau(k)}}(A_{\vec b}\cap E_{\sigma(k)}^c))-\mu(A_{\vec a} \cap A_{\vec b}\cap E_{\sigma(k)}^c)\Big|<\frac{\mu(A_{\vec a}\cap E_{\sigma(k)}^c)\mu(A_{\vec b}\cap E_{\sigma(k)}^c)}{t}.
\end{equation}
\end{enumerate}
Note that \eqref{eq:RigidPortion} 
implies that $T$ is rigid along the 
subsequence $(m_k)_{k\in \N},$ i.e., for any $A,B\in\mathcal B$, 
$$
\lim_{k\rightarrow\infty}\mu(A\cap T^{-m_k}B)=\mu(A\cap B).
$$

To verify that \eqref{0.eq:MainEquation} holds, it suffices to show that for any $A,B\in\mathcal B$ with $\mu(A),\mu(B)>0$, there is $k\in\N$ arbitrarily large such that  $$\mu(A\cap T^{-m_k}B)>0.$$ 
First, let $\mathcal{A}_{n^2}$ denote the 
sub-algebra generated by the partition $\{A_{\vec a}: \vec a\in \{0,1\}^{n^2} \}$ and observe that for any $\vec a\in \{0,1\}^{n^2}$, $\mathbbm {E}(\mathbbm{1}_A | \mathcal{A}_{n^2})=2^{n^2}\mu(A\cap A_{\vec a})$ almost surely on $A_{\vec a}$. Also, Levy's zero-one law implies $\mathbbm {E}(\mathbbm{1}_A | \mathcal{A}_{n^2})\xrightarrow{} \mathbbm{1}_A$ almost surely. Therefore, for $t\in\N$ large enough the set $R_A$ formed by those $\vec a\in \{0,1\}^{N_t^2}$ for which 
$$
\mu(A\cap A_{\vec a})>\frac{1-\mu(B)/128}{2^{N_t^2}}
$$
has more than  $\frac{\mu(A)}{2}2^{N_t^2}$ elements and the set $R_B$ formed by those $\vec b\in \{0,1\}^{N_t^2}$ for which 
$$
\mu(B\cap A_{\vec b})>\frac{1-\mu(A)/128}{2^{N_t^2}}
$$
has more than $\frac{\mu(B)}{2}2^{N_t^2}$.

We now fix such $t\in \N$ and for $\vec\xi\in\{0,1\}^{2N_t+1}$, we define the set
$$ G_A(\vec \xi):=\Big\{ \vec a \in R_A: 
\mu(A\cap A_{\vec a} \cap E_{\vec \xi})> 
\frac{1-\mu(B)/32}{2^{(N_t+1)^2}}\Big\}.$$
For each $\vec a\in R_A$, at most $(2^{2N_t+1}/4)$ vectors $\vec\xi\in \{0,1\}^{2N_t+1}$ fail this inequality. Otherwise, if the number of such vector is $N(\vec a)$, then using that 
$$\sum_{\vec\xi}\mu(A\cap A_{\vec a}\cap E_{\vec\xi}) =\mu(A\cap A_{\vec a}),$$
we would obtain 
\begin{align*}
\mu(A\cap A_{\vec a}) & \leq N(\vec a)\frac{(1-\mu(B)/32)}{2^{(N_t+1)^2}} + (2^{2N_t+1}-N(\vec a))\frac{1}{2^{(N_t+1)^2}} \\
& \leq (2^{2N_t+1}-N(\vec a)\mu(B)/32)\frac{1}{2^{(N_t+1)^2}}\leq (1-\mu(B)/128)\frac{1}{2^{N_t^2}},
\end{align*}
contradicting the choice of $\vec a\in R_A$. Thus, by a double counting argument, more than half of the vectors $\vec\xi$ satisfy $|G_A(\vec\xi)|>|R_A|/2$. The analogous conclusion holds for the set  
$$G_B(\vec\xi):=\Big\{\vec b\in R_B: \mu(B\cap A_{\vec b}\cap E_{\vec\xi})> \frac{
1-\mu(A)/32}{2^{(N_t+1)^2}}\Big\}.$$ 
Hence there exists $\vec\xi$ such that $|G_A(\vec\xi)|>|R_A|/2$ and $|G_B(\vec\xi)|>|R_B|/2$. Choose $$k\in \Big\{\sum_{j=1}^{t-1}2^{2N_j+1}+1,...,\sum_{j=1}^{t}2^{2N_j+1}\Big\}$$ with $\sigma(k)=\vec\xi$, and put $Q_A=G_A(\vec\xi)$ and $Q_B=G_B(\vec\xi)$.
Finally, we consider the sets
$$C=\bigcup_{\vec a\in Q_A}(A_{\vec a}\cap E_{\vec\xi}), \qquad \text{and} \qquad D=\bigcup_{\vec b\in Q_B}(A_{\vec b}\cap E_{\vec\xi}).$$ By \eqref{eq:MixingPortion} and disjointness of the cylinders, 
$$\mu(C\cap T^{-m_{\tau(k)}}D)> |Q_A||Q_B|\frac{t-1}{t}2^{-(2N_t^2+2N_t+1)}.$$ 
Moreover, 
$$\mu(C\setminus A) <\frac{|Q_A|\mu(B)}{32}2^{-(N_t+1)^2} <\frac{|Q_A||Q_B|}{8}2^{-(2N_t^2+2N_t+1)},$$ where we used that $|Q_B|>|R_B|/2>\mu(B)2^{N_t^2}/4$. Similarly, $$\mu(D\setminus B) <\frac{|Q_A||Q_B|}{8}2^{-(2N_t^2+2N_t+1)}.$$ 
It follows that 
\begin{multline*} 
\mu(A\cap T^{-m_{\tau(k)}}B) \ge \mu((A\cap C)\cap T^{-m_{\tau(k)}}(B\cap D))\ 
\\\ge \mu(C\cap T^{-m_{\tau(k)}}D) -\mu(C\setminus A)-\mu(D\setminus B)\ 
> |Q_A||Q_B|2^{-(2N_t^2+2N_t+1)} \left(\frac{t-1}{t}-\frac14\right)>0. 
\end{multline*}
We are done.
\end{proof}

\subsection{Proof of Theorem  \ref{generic whirly of all orders}}
By a similar argument to the one used in the previous section, we now present the proof of Theorem 
\ref{generic whirly of all orders}. The key idea in the proof of the $\ell$-dimensional version relies
in an appropriate modification of the families 
$\mathcal{O}_{L,M,N}$. Under this variation, the 
transformations admit a single subsequence $(m_k)_{k\in\N}$ 
that gives a mixing lower bound simultaneously 
on $\ell$ different cylinders. For simplicity in notation we will only prove the case $\ell=2$. While it is not obvious from this argument how to obtain the single sequence $(m_k)_{k\in\N} $ that makes $T^{\otimes \ell}$ sequentially whirly for all $\ell\in \N$, we explain the necessary ideas to achieve this at the end of the section.

Precisely, for $L,M,N\in\N$ fixed, we define the set of transformations $\mathcal O'_{L,M,N}$ as

\begin{equation}
\begin{split}
&\Bigg\{T\in\mathscr A\,|\,\forall \vec \xi=(\vec \xi_1, \vec \xi_2)\in\{0,1\}^{2N+1}\times \{0,1\}^{2N+1}\  \exists k(\vec \xi) \in\N\cap [M,\infty)\ \forall \vec a,\vec b\in\{0,1\}^{\leq N^2},\,\\
&\mu((A_{\vec a}\cap E_{\vec \xi_i})\cap T^{-n_{k(\vec \xi)}}(A_{\vec b}\cap E_{\vec \xi_i}))>\frac{L-1}{L}\frac{\mu(A_{\vec a}\cap E_{\vec \xi_i})\mu(A_{\vec b}\cap E_{\vec \xi_i})}{\mu(E_{\vec \xi_i})}\quad \text{for $i=1,2$,}\\
&\Big|\mu((A_{\vec a}\cap E_{\vec \xi}^c)\cap T^{-n_{k(\vec \xi)}}(A_{\vec b}\cap E_{\vec \xi}^c))-\mu(A_{\vec a}\cap A_{\vec b}\cap E_{\vec \xi}^c)\Big|<\frac{\mu(A_{\vec a}\cap E_{\vec \xi}^c)\mu(A_{\vec b}\cap E_{\vec \xi}^c)}{L} \Bigg\},
\end{split}
\end{equation}
where $E_{\vec \xi}=E_{\vec \xi_1} \cup E_{\vec \xi_2}$.

Similarly to (\ref{choice of wm transformations}), for each $N\in \N$ we pick asymptotically independent subsequences $(m_k^{(\vec \xi)})_{k \in \mathbb N}$ of $(n_k)_{k \in \mathbb N}$, for $\vec \xi \in \{0,1\}^{2N+1}\times \{0,1\}^{2N+1}$. Then, applying \cite[Theorem 1.6]{zelada2023GaussianETDS} once again, we find an increasing sequence $(s_k)_{k\in\N}$ in $\N$ with the property that for every $\vec \eta\in\{0,1\}^{2N+1}$, there exists a weakly mixing transformation
$T_{\vec \eta}\in\mathscr A$ such that for every $\vec \xi=(\vec \xi_1,\vec \xi_2)\in\{0,1\}^{2N+1}\times \{0,1\}^{2N+1}$ and every $A,B\in\mathcal B$,
\begin{equation}\label{choice of wm transformations_2}
\lim_{k\rightarrow\infty}\mu(A\cap T_{\vec \eta}^{-m_{s_k}^{(\vec \xi)}}B)=\begin{cases}
    \mu(A)\mu(B),\text{ if }\vec \eta \in \{\vec \xi_1,\vec \xi_2\},\\
    \mu(A\cap B)\text{ if }\vec \eta \notin \{\vec \xi_1,\vec \xi_2\}.
\end{cases}
\end{equation}

To simplify the 
notation, we once again assume without loss 
of generality that $s_k=k$.

Repeating the process of the proof of Theorem \ref{0.MainResult}, we first show an analogue of Lemma \ref{lem:dense_G-delta}, and then that any transformation in the constructed dense $G_{\delta}$ set possesses the desired properties.

\begin{lem}\label{lem:dense_G-delta_2-dimensional}
For each $L,M\in\N$, the set $\mathcal O'_{L,M}:=\bigcup_{N=M}^\infty\mathcal O'_{L,M,N}$ is dense in the topology of $\mathscr {A}$.    
\end{lem}

\begin{proof}
The proof is almost the same as that of Lemma 
\ref{lem:dense_G-delta}. Namely, fix $T_0 \in \mathscr A$, an open 
neighborhood $U$ of $T_0$, some $N$ sufficiently 
large, and without loss of generality assume 
that 
the transformations $T_{\vec \eta}$, $\vec \eta\in \{0,1\}^{2N+1}$, satisfy $\{T_{\vec \eta}\,|\,\vec \eta \in\{0,1\}^{2N+1}\}\subset B_{\partial}(R,\delta)$, for $\delta>0$ sufficiently small and $R\in \mathscr A$ chosen as in Lemma \ref{lem:dense_G-delta}. 

We then consider the transformations $T_N$ defined in Lemma \ref{lem:dense_G-delta}, namely, 
$$T_{N}\omega=
    \pi_{N,\vec \eta}^{-1}T_{\vec \eta}(\pi_{N,\vec \eta}\omega),\,\text{ whenever }\omega\in E_{\vec \eta}.
$$
The proof that $T_N\in U$ for $N\in \N$ large enough is the same as the proof in Lemma \ref{lem:dense_G-delta}. It is also clear that \eqref{choice of wm transformations_2} implies that 
for every $\vec \xi=(\vec \xi_1,\vec \xi_2) \in\{0,1\}^{2N+1}\times \{0,1\}^{2N+1}$, and every $\vec a,\vec b\in\{0,1\}^{\leq N^2}$, 
$$
\lim_{k\rightarrow\infty}\mu((A_{\vec a}\cap E_{\vec \xi_j})\cap T^{-m_k^{(\vec \xi)}}_{N}(A_{\vec b}\cap E_{\vec \xi_j}))
=\frac{\mu(A_{\vec a}\cap E_{\vec \xi_j})\mu(A_{\vec b}\cap E_{\vec \xi_j})}{\mu(E_{\vec \xi_j})},
$$
for $j=1,2$. Finally, observe that  $E_{\xi}^c = \bigcup_{\vec\eta \notin \{\vec\xi_1, \vec\xi_2\}} E_{\vec\eta}$, which is a disjoint union of $T_N$-invariant pieces, and therefore \eqref{choice of wm transformations_2} gives
$$
\lim_{k\to\infty} \mu\big((A_{\vec a} \cap E_{\vec \xi}^c) \cap T_N^{-m_k^{(\vec \xi)}}(A_{\vec b} \cap E_{\vec\xi}^c)\big)= \sum_{\vec\eta \notin \{\vec\xi_1, \vec\xi_2\}} \mu(E_{\vec\eta}) \mu(A_{\vec a} \cap A_{\vec b}) = \mu(A_{\vec a} \cap A_{\vec b} \cap E^c_{\boldsymbol\xi}).$$
The last two equalities allow us to choose $k=k(\vec \xi)$, given $\vec \xi \in \{0,1\}^{2N+1}\times \{0,1\}^{2N+1}$ so that $T_N$ satisfies the conditions of $\mathcal{O}'_{L,M,N}$ along $m_k^{(\vec \xi)}$, and the proof is complete.
\end{proof}

Letting now $\mathcal{O}'=\bigcap_{L,M}\mathcal{O}_{L,M}'$it follows by Lemma \ref{lem:dense_G-delta_2-dimensional} that this is a dense $G_{\delta}$ set in $\mathscr{A}$. We are now ready to prove Theorem \ref{generic whirly of all orders}.

\begin{proof}[Proof of Theorem \ref{generic whirly of all orders} for the case $\ell=2$.]
It suffices to show that each $T\in \mathcal{O}'$ is sequentially whirly of (cartesian) order $2$ along a subsequence $(m_k)$ of $(n_k)$.

By definition, if $T\in\mathcal O'$, one can find  an increasing sequence $(N_k)_{k\in\N}$ in $\N$, and a bijection $\sigma:\N\rightarrow \bigcup_{k\in\N} \{0,1\}^{2N_k+1}$ with the following properties: 
\begin{enumerate}[(i)]
    \item For each $k\in\N$, 
    $\sigma\Big(\Big\{\sum_{j=1}^{k-1}2^{2N_j+1}+1,...,\sum_{j=1}^{k}2^{2N_j+1}\Big\}\Big)=\{0,1\}^{2N_k+1}.$
    \item \label{item1}For every $t\in\N$ and every $i_1,i_2\in \{\sum_{j=1}^{t-1}2^{2N_j+1}+1,...,\sum_{j=1}^{t}2^{2N_j+1}\}$ there is $k=k(\xi_1,\xi_2)\in \N$ with $\xi_1:=\sigma(i_1)$ and $\xi_2:=\sigma(i_2)$ such that, for every $\vec a,\vec b\in \{0,1\}^{\leq N_t^2}$ and $j\in \{1,2\}$,
\begin{equation}\label{eq:MixingPortion_2}
\mu\Big((A_{\vec a}\cap E_{\sigma(i_j)})\cap T^{-n_k}(A_{\vec b}\cap E_{\sigma(i_j)})\Big)>\frac{t-1}{t}\frac{\mu(A_{\vec a}\cap E_{\sigma(i_j)})\mu(A_{\vec b}\cap E_{\sigma(i_j)})}{\mu(E_{\sigma(i_j)})}
\end{equation}
and
\begin{multline}\label{eq:RigidPortion_2}
\Big|\mu\Big((A_{\vec a}\cap E_{i_1,i_2}^c)\cap T^{-n_k}(A_{\vec b}\cap E_{i_1,i_2}^c)\Big)-\mu(A_{\vec a} \cap A_{\vec b}\cap E_{i_1,i_2}^c)\Big|\\
<\frac{\mu(A_{\vec a}\cap E_{i_1,i_2}^c)\mu(A_{\vec b}\cap E_{i_1,i_2}^c)}{t},
\end{multline}
where $E_{i_1,i_2}=E_{\sigma(i_1)}\cup E_{\sigma(i_2)}$. If we define $$K(t)=\{k(\xi_1,\xi_2):\ \xi_1,\xi_2\in \{0,1\}^{2N_{t}+1}\},$$ without loss of generality we can assume that $\min K(t)>\max K(t-1)$.
\end{enumerate}

Let $r_1<r_2<\cdots$ be the increasing enumeration of $\cup_{t\in\N}K(t)$, and set $m_i=n_{r_i}$. 

The fact that any $T\in \mathcal{O}'$ is rigid along $(m_i)$ follows by \eqref{eq:RigidPortion_2} just as it follows in the 1-dimensional case by \eqref{eq:RigidPortion}. We are left with showing that any $T\in \mathcal{O}'$ is such that $T\times T$ satisfies the 2-dimensional analogue of \eqref{0.eq:MainEquation} along $(m_k)$. 

Let $t\in \N$. For every $\vec\xi = (\vec\xi_1, \vec\xi_2) \in \{0,1\}^{2N_t+1}\times \{0,1\}^{2N_t+1}$, let $i\in\N$ be such that $r_i=k(\xi_1,\xi_2)$, let $\mathbb E_{\vec\xi} := E_{\vec\xi_1} \times E_{\vec\xi_2}$, and
for $\vec a = (\vec a_1, \vec a_2)$ with $\vec a_j \in \{0,1\}^{N_t^2}$, we let
$\mathbb A_{\vec a} := A_{\vec a_1} \times A_{\vec a_2}.$ Observe that \eqref{eq:MixingPortion_2} gives 
\begin{multline}\label{eq:mixing_product}
(\mu\otimes \mu)\Big((\mathbb A_{\vec a} \cap \mathbb E_{\vec\xi}) \cap (T\times T)^{-m_i}(\mathbb A_{\mathbf b} \cap \mathbb E_{\vec\xi})\Big)
= \prod_{j=1}^2 \mu\big((A_{\vec a_j} \cap E_{\vec\xi_j}) \cap T^{-m_i}(A_{\vec b_j} \cap E_{\vec\xi_j})\big) \\
> \left(\frac{t-1}{t}\right)^2\ \frac{(\mu\otimes \mu)(\mathbb A_{\vec a} \cap \mathbb E_{\vec\xi}) (\mu\otimes \mu)(\mathbb A_{\vec b} \cap \mathbb E_{\vec\xi})}{(\mu \otimes \mu)(\mathbb E_{\vec\xi})}.
\end{multline}
Let $A,B\in \mathcal{B}\otimes \mathcal{B}$ be sets with $(\mu\otimes \mu)(A)>0$, $(\mu\otimes \mu)(B)>0.$ To finish the proof it suffices to verify that
\begin{equation}\label{sweeping out eq to prove}
(\mu\otimes \mu)(A\cap (T\times T)^{-m_k}B)>0,    
\end{equation}
for arbitrarily large $k\in \N$. 

If $P_t = 2^{2N_t^2}$, it follows by Levy's zero-one law, that for all sufficiently large $t$, the collection $R_A$ of those $\vec a$ for which
$$(\mu\otimes \mu)(A \cap \mathbb A_{\vec a}) > \frac{1 - (\mu\otimes \mu)(B)/128}{P_t}$$
has cardinality $|R_A| > \frac{(\mu\otimes \mu)(A)}{2} P_t$, and the collection $R_B$ of those $\vec b$ for which
$$(\mu\otimes \mu)(B \cap \mathbb A_{\vec b}) > \frac{1 - (\mu\otimes \mu)(A)/128}{P_t}$$
has cardinality $|R_B| > \frac{(\mu\otimes \mu)(B)}{2} P_t$. 

Moreover, if $Q_t = 2^{4N_t+2}$ a similar double-counting argument as in the proof of Theorem \ref{0.MainResult}, shows that for $t$ as above, there is $\vec \xi=(\vec \xi_1,\vec \xi_2)\in \{0,1\}^{2N_t+1}\times \{0,1\}^{2N_t+1}$ such that $|G_A(\vec \xi)|>|R_A|/2$ and $|G_B(\vec \xi)|>|R_B|/2$, where 
$$G_A(\vec \xi)= \left\{ \vec a \in R_A : (\mu\otimes \mu)(A \cap \mathbb A_{\vec a} \cap \mathbb E_{\vec\xi}) > \frac{1 - (\mu\otimes \mu)(B)/32}{P_t Q_t} \right\} $$
and 
$$G_B(\vec \xi)= \left\{ \vec b \in R_B : (\mu\otimes \mu)(B \cap \mathbb A_{\vec b} \cap \mathbb E_{\vec\xi}) > \frac{1 - (\mu\otimes \mu)(A)/32}{P_t Q_t} \right\}. $$
We fix such a $\vec \xi$ and finally define the sets
$$C := \bigcup_{\vec a \in G_A(\vec \xi)} (\mathbb A_{\vec a} \cap \mathbb E_{\vec\xi}), \qquad D := \bigcup_{\vec b \in G_B(\vec \xi)} (\mathbb A_{\vec b} \cap \mathbb E_{\vec\xi}).$$
Let $i\in\N$ be such that $r_i=k(\vec \xi)$. Following the calculations in the proof of Theorem \ref{0.MainResult}, by \eqref{eq:mixing_product} and the disjointness of cylinder sets it follows that
$$(\mu\otimes \mu)(C \cap (T\times T)^{-m_i} D) - (\mu\otimes \mu)(C \setminus A) - (\mu\otimes \mu)(D \setminus B) 
> \frac{|G_A(\vec \xi)| |G_B(\vec \xi)|}{P_t^2 Q_t} \left( \left(\frac{t-1}{t}\right)^2 - \frac{1}{4} \right),$$ 
which is positive for $t$ large enough. 
This proves \eqref{sweeping out eq to prove}, since 
\begin{align*} 
(\mu \otimes \mu)(A\cap (T\times T)^{-m_i}B) &\ge (\mu \otimes \mu)((A\cap C)\cap (T\times T)^{-m_i}(B\cap D))\ \\
&\ge (\mu\otimes \mu)(C\cap (T\times T)^{-m_i}D) -(\mu\otimes \mu)(C\setminus A)-(\mu\otimes \mu)(D\setminus B). 
\end{align*}
Since $t$ can be taken arbitrarily large, the corresponding $i\in \N$ can also be taken 
arbitrarily large.
\end{proof}

In order to obtain a single subsequence $(m_k)$ of $(n_k)$ along which the sequentially whirly property for $T^{\otimes \ell}$ is witnessed for all $\ell$, we need to modify the family $\mathcal{O}'_{L,M,N}$ so that, as $N$ increases we can witness the mixing behaviour for increasing number of cylinder sets. More precisely, we can choose an appropriate increasing sequence $(s(\ell))_{\ell}$ and define, for each $N\in [s(\ell),s(\ell+1))$, the sets
\begin{equation*}
\begin{split}
\mathcal O'_{L,M,N}:=\Bigg\{T\in\mathscr A\,|\,\forall \vec \xi=(\vec \xi_1,\ldots, \vec \xi_\ell)\in(\{0,1\}^{2N+1})^{\otimes \ell}\ \exists k(\vec \xi) \in\N\cap [M,\infty)\ \forall \vec a,\vec b\in\{0,1\}^{\leq N^2},\,\\
\mu((A_{\vec a}\cap E_{\vec \xi_i})\cap T^{-n_{k(\vec \xi)}}(A_{\vec b}\cap E_{\vec \xi_i}))>\frac{L-1}{L}\frac{\mu(A_{\vec a}\cap E_{\vec \xi_i})\mu(A_{\vec b}\cap E_{\vec \xi_i})}{\mu(E_{\vec \xi_i})} \quad \text{ for all $i=1,\cdots,\ell$}, \\
\text{and }|\mu((A_{\vec a}\cap E_{\vec \xi}^c)\cap T^{-n_{k(\vec \xi)}}(A_{\vec b}\cap E_{\vec \xi}^c))-\mu(A_{\vec a}\cap A_{\vec b}\cap E_{\vec \xi}^c)|<\frac{\mu(A_{\vec a}\cap E_{\vec \xi}^c)\mu(A_{\vec b}\cap E_{\vec \xi}^c)}{L} \Bigg\},
\end{split}
\end{equation*}
where $E_{\vec \xi}=E_{\vec \xi_1} \cup\cdots \cup E_{\vec \xi_{\ell}}$.
The rest of the argument is essentially the same, although the notation becomes slightly more involved. 

\subsection{Proof of Theorem \ref{0.thm:BadSequence}}

The proof of Theorem \ref{0.thm:BadSequence} again follows that of Theorem \ref{0.MainResult}. Like the proof of Theorem \ref{generic whirly of all orders}, we devise suitable modifications of the family of transformations 
$\mathcal{O}_{L,M,N}$, but we now focus on improving the quantitative rigidity estimates rather than altering the mixing behaviour. Roughly speaking, this amounts to choosing a rigidity sequence along which the iterates converge sufficiently rapidly.

Borrowing again terminology from the previous sections, we now define, for $L,M,N$ fixed: 
\begin{equation*}
\begin{split}\label{weak mixing and rigid bounds part 3}
\mathcal O''_{L,M,N}:=&\Bigg\{T\in\mathscr A\,|\,\forall \vec \xi\in\{0,1\}^{2N+1}\ \exists k(\vec \xi) \in\N\cap [M,\infty)\ \forall \vec a,\vec b\in\{0,1\}^{\leq N^2},\,\\
&\mu((A_{\vec a}\cap E_{\vec \xi})\cap T^{-n_{k(\vec \xi)}}(A_{\vec b}\cap E_{\vec \xi}))>\frac{L-1}{L}\frac{\mu(A_{\vec a}\cap E_{\vec \xi})\mu(A_{\vec b}\cap E_{\vec \xi})}{\mu(E_{\vec \xi})},\quad \text{and}\\
&\Big|\mu((A_{\vec a}\cap E_{\vec \xi}^c)\cap T^{-n_{k(\vec \xi)}}(A_{\vec b}\cap E_{\vec \xi}^c))-\mu(A_{\vec a}\cap A_{\vec b}\cap E_{\vec \xi}^c)\Big|<\mu(E_{\vec \xi})\frac{\mu(A_{\vec a}\cap E_{\vec \xi}^c)\mu(A_{\vec b}\cap E_{\vec \xi}^c)}{L}.\Bigg\}
\end{split}
\end{equation*}
(Let $L>1$. Observe that, unlike $\mathcal O_{L,M,N}$, for any $T\in\mathscr A$ and any distinct $\vec \xi,\vec \eta\in\{0,1\}^{2N+1}$, one cannot have $k(\vec \xi)=k(\vec \eta)$. Indeed, if $k=k(\vec \xi)=k(\vec \eta)$, one has that for any disjoint $A_{\vec a},A_{\vec b}$,
\begin{multline*}
\frac{(L-1)\mu(A_{\vec a})\mu(A_{\vec b})\mu(E_{\vec \xi})}{L}<\mu((A_{\vec a}\cap E_{\vec \xi})\cap T^{-n_{k}}(A_{\vec b}\cap E_{\vec \xi}))\\
\leq\mu((A_{\vec a}\cap E_{\vec \eta}^c)\cap T^{-n_{k}}(A_{\vec b}\cap E_{\vec \eta}^c))<\frac{\mu(A_{\vec a})\mu(A_{\vec b})\mu(E_{\vec \xi})}{L},
\end{multline*}
which is impossible.)\\

As in \eqref{choice of wm transformations},  for any $N\in\N$ and $\vec \xi\in\{0,1\}^{2N+1}$, we can choose asymptotically independent sequences $(m^{(\vec \xi)}_k)_{k\in\N}\subseteq (n_k)_{k\in\N}$  and thus there is $(s_k)_{k\in\N}$ in $\N$ with the property that for every   $\vec \eta\in\{0,1\}^{2N+1}$  there exists a weakly mixing transformation
$T_{\vec \eta}\in\mathscr A$ such that for every  $\vec \xi\in\{0,1\}^{2N+1}$ and every $A,B\in\mathcal B$,
\begin{equation*}
\lim_{k\rightarrow\infty}\mu(A\cap T_{\vec \eta}^{-m_{s_k}^{(\vec \xi)}}B)=\begin{cases}
    \mu(A)\mu(B),\text{ if }\vec \eta=\vec \xi,\\
    \mu(A\cap B)\text{ if }\vec \eta\neq \vec \xi.
\end{cases}
\end{equation*}

Then, similarly to the proofs of Lemmas \ref{lem:dense_G-delta} and \ref{lem:dense_G-delta_2-dimensional}, we recover the following result.

\begin{lem}\label{lem:dense_G-delta for non whirly of order 2}
For each $L,M\in\N$, the set $\mathcal O''_{L,M}:=\bigcup_{N=M}^\infty\mathcal O''_{L,M,N}$ is dense in the topology of $\mathscr {A}$.        
\end{lem}

We are now ready to prove Theorem \ref{0.thm:BadSequence}.

\begin{proof}[Proof of Theorem \ref{0.thm:BadSequence}]
It suffices to show that for any $T\in \mathcal{O}'':=\bigcap_{L,M}\mathcal{O}''_{L,M}$ there is a subsequence $(s_k)_{k\in\N}$ of $(n_k)_{k\in\N}$ such that $T$ is sequentially whirly along $(s_k)_{k\in \N}$, but $T\times T$ is not sequentially whirly along $(s_k)_{k\in\N}$. 

Now, if $T\in\mathcal O''$, one can find a subsequence $(s_k)_{k\in\N}$ of $(n_k)_{k\in\N}$, an increasing sequence $(N_k)_{k\in\N}$ in $\N$, and a bijection $\sigma:\N\rightarrow \bigcup_{k\in\N} \{0,1\}^{2N_k+1}$ with the following properties:
\begin{enumerate}[(i)]
    \item For each $k\in\N$, $$\sigma\Big(\Big\{\sum_{j=1}^{k-1}2^{2N_j+1}+1,...,\sum_{j=1}^{k}2^{2N_j+1}\Big\}\Big)=\{0,1\}^{2N_k+1}.$$
    \item For every $t\in\N$, every $\vec a,\vec b\in \{0,1\}^{\leq N_t^2}$, and every $k\in \{\sum_{j=1}^{t-1}2^{2N_j+1}+1,...,\sum_{j=1}^{t}2^{2N_j+1}\}$,
\begin{equation}\label{eq:MixingPortion''}
\mu\Big((A_{\vec a}\cap E_{\sigma(k)})\cap T^{-s_k}(A_{\vec b}\cap E_{\sigma(k)})\Big)>\frac{t-1}{t}\frac{\mu(A_{\vec a}\cap E_{\sigma(k)})\mu(A_{\vec b}\cap E_{\sigma(k)})}{\mu(E_{\sigma(k)})}
\end{equation}
and
\begin{multline}\label{eq:RigidPortion''}
\Big|\mu((A_{\vec a}\cap E_{\sigma(k)}^c)\cap T^{-s_k}(A_{\vec b}\cap E_{\sigma(k)}^c))-\mu(A_{\vec a} \cap A_{\vec b}\cap E_{\sigma(k)}^c)\Big|\\
<\mu(E_{\sigma(k)})\frac{\mu(A_{\vec a}\cap E_{\sigma(k)}^c)\mu(A_{\vec b}\cap E_{\sigma(k)}^c)}{t}.
\end{multline}
\end{enumerate}
The proof that $T$ is sequentially whirly along $(s_k)_{k\in\N}$ is the same as the proof of Theorem \ref{0.MainResult}. Hence, it only remains to show that $T\times T$ is not sequentially whirly along $(s_k)_{k\in\N}$. 

Let $A\in \mathcal{B}$ be the cylinder $A=\{x\in \{0,1\}^{\N}:x(1)=1\}$ and let $B=\{0,1\}^\N\setminus A$. For $t\in \N$ and $k=k(t)$ as in \eqref{eq:MixingPortion''} and \eqref{eq:RigidPortion''}, we have that
$$B\cap T^{-s_k}A \subset (E_{\sigma(k)}\cup T^{-s_k}E_{\sigma(k)})\cup ((B\cap E^{c}_{\sigma(k)}) \cap T^{-s_k}(A\cap E^{c}_{\sigma(k)})).$$

Then, writing $A$ and $B$ as unions over disjoint cylinders $A_{\vec a}$, for $\vec a\in \{0,1\}^{\leq N_t^2}$, and summing over these in \eqref{eq:RigidPortion''}, it follows that
$$\mu((B\cap E^{c}_{\sigma(k)}) \cap T^{-s_k}(A\cap E^{c}_{\sigma(k)}))<\mu(E_{\sigma(k)})\frac{\mu(B\cap E^c_{\sigma(k)})\mu(A\cap E^c_{\sigma(k)})}{t}\leq \frac{1}{t2^{2N_t+1}},$$
where we have used that $A_{\vec a}\cap A_{\vec b}=\emptyset$ if $A_{\vec a}\subset A$ and $A_{\vec b}\subset B$ and $\sigma(k)\in \{0,1\}^{2N_t+1}$. Consequently, 
$$\mu(B\cap T^{-s_k}A)< \frac{2}{2^{2N_t+1}}+\frac{1}{t2^{2N_t+1}}\leq\frac{3}{2^{2N_t+1}}.$$
This implies that $$(\mu\otimes \mu)((T\times T)^{-s_k}(A\times A)\cap (B\times B))<9/(2^{2N_t+1})^2.$$ Since for every $t\in \N$, there are $2^{2N_t+1}$ choices of $k(t)\in D_t=\Big\{\sum_{j=1}^{t-1}2^{2N_j+1}+1,...,\sum_{j=1}^{t}2^{2N_j+1}\Big\}$ as above, we have that 

\begin{align*}
(\mu\otimes \mu)\Big((B\times B)\cap \bigcup_{k=1}^{\infty}(T\times T)^{-s_k}(A\times A)\Big) & \leq \sum_{t=1}^{\infty} \sum_{k\in {D_t}}(\mu\otimes \mu)((B\times B)\cap (T\times T)^{-s_k}(A\times A)) \\
&\leq \sum_{t=1}^{\infty} \frac{9}{2^{2N_t+1}}.
\end{align*}
Since $(N_t)_{t\in\N}$ can be chosen to grow sufficiently fast, we can obtain that  

$$(\mu\otimes \mu)\Big((B\times B)\cap \bigcup_{k=1}^{\infty}(T\times T)^{-s_k}(A\times A)\Big)<\frac{1}{4}.$$
Therefore, $T\times T$ is not sequentially whirly along $(s_k)_{k\in\N}$, since
\begin{align*}
(\mu\otimes \mu)\Big(\bigcup_{k=1}^{\infty}(T\times T)^{-s_k}(A\times A)\Big)<1.    
\end{align*}
\end{proof}
\section{Rigid, weakly mixing transformations which are not whirly}

Since the work of Glasner and Weiss, it is known that any  whirly transformation is also rigid and weak mixing. In this section, we prove Proposition \ref{0.lem:Non-whirly}, showing in particular that not every rigid and weak mixing transformation is whirly. Our proof relies in the fact that for any set $E\subseteq \Z$ with sufficient additive structure (see \eqref{3.eq:GS-IP} below) one can always find a  systems $(Y,\mathcal A,\nu, S)$ with the property that for some set  $A\in\mathcal A$ with $\nu(A)=1/2$ and $\epsilon$ sufficiently small, one has  
$$\{n\in\Z\,|\,|\nu(A\cap S^{-n}A)-\nu(A)|<\epsilon\}\subseteq E.$$

We recall that every finite  symmetric Borel measure $\sigma$ on $\mathbb T$ determines a unique Borel probability measure $\gamma$ on $\mathbb R^{\mathbb Z}$ under which the coordinate process $X_n(x)=x_n$ is centered stationary Gaussian and satisfies
\[
\mathbb E_\gamma(X_nX_m)
=\widehat{\sigma}(n-m)
=\int_{\mathbb T}e^{2\pi i(n-m)t}d\sigma(t),
\qquad n,m\in\mathbb Z.
\]
The measure $\gamma$ is invariant under the shift action $S:\R^\Z\to \R^\Z$ defined by $[S\omega](n)=\omega(n+1)$. The measure preserving system $(\mathbb R^{\mathbb Z},\mathcal B(\mathbb R^{\mathbb Z}),\gamma,S)$ is known as the Gaussian system associated to the spectral measure $\sigma$. 
An important feature of this construction is that sequential  mixing and rigidity can be characterized in terms of the Fourier coefficients of the spectral measure $\sigma$:
\begin{enumerate}
\item [G.1] (Cf. Theorem 2.3 item (i) in \cite{zelada2023GaussianETDS}) For any sequence $(n_k)_{k\in\N}$ in $\Z$ one has that  for every $A,B\in\mathcal B(\mathbb R^{\mathbb Z})$,
$$\lim_{k\rightarrow\infty}\gamma(A\cap S^{-n_k}B)=\gamma(A)\gamma(B)$$
 if and only if  for every $m\in\Z$,
 $\lim_{k\rightarrow\infty}\widehat\sigma(m+n_k)=0.$
 \item [G.2] (Cf. Theorem 2.3 item (ii) in \cite{zelada2023GaussianETDS}) For any sequence $(n_k)_{k\in\N}$ in $\Z$ one has that  for every $A,B\in\mathcal B(\mathbb R^{\mathbb Z})$,
$$\lim_{k\rightarrow\infty}\gamma(A\cap S^{-n_k}B)=\gamma(A\cap B)$$
 if and only if  
 $\lim_{k\rightarrow\infty}\widehat\sigma(n_k)=\widehat\sigma(0).$
\end{enumerate}
This correspondence has been used, for instance, in \cite{BdJLRJournalVersion,ZelIP0Khintchine2023}.
For further details about Gaussian systems, see \cite[Chapter 11]{MR2186251} and \cite[Chapter 8 and 14]{MR832433}.
\begin{rem}
     When $\sigma\neq0$, the  probability space $(\R^Z,\mathcal{B}(\R^\Z),\gamma)$ is standard and nonatomic, and hence is isomorphic modulo null sets to the unit interval equipped with Lebesgue measure (see \cite[Theorem 17.41]{KechrisClassicDescriptiveSetTheory}). Hence, in this case, the Gaussian system associated to $\sigma$ is  measure-theoretically isomorphic to
$([0,1],\mathcal B([0,1]),\mu,T)$
for some $T\in\mathscr A$, where $\mu$ denotes Lebesgue measure.
\end{rem}

As a key step in the proof of Proposition \ref{0.lem:Non-whirly}, we show the following Fourier analytic lemma. For any sequences $(n_k)_{k\in\N}$ and $(q_k)_{k\in\N}$ in $\N$, we will let  the generalized symmetric IP-set generated by $(n_k)_{k\in\N}$ and $(q_k)_{k\in\N}$ to be the set
\begin{multline}\label{3.eq:GS-IP}
\Omega((n_k),(q_k)):=\\
\Big\{\sum_{j\in\N}c_jn_j\,|\,\forall j\in\N,\,c_j \in \{-q_j,...,q_j\}\text{ and }c_j=0\text{ for all but finitely many }j\in\N\Big\}.
\end{multline}
\begin{lem}[Cf. Theorem 4.1 in \cite{Adams_Abdalaoui}]\label{fourier-analytic lemma}
    Let $(q_k)_{k\in\N}$, $(n_k)_{k\in\N}$ be sequences in $\N$ and suppose that for any $N\in\N$ and any pair of different $N$-tuples $(c_i)_{i=1}^N,(d_i)_{i=1}^N$ with  $c_i,d_i\in \{-q_i,\ldots,q_i\}$ for each $i\in \{1,\ldots,N\}$,
    $$
\sum_{j=1}^Nc_jn_j\neq \sum_{j=1}^Nd_jn_j.
    $$
    Then, there is a Borel probability measure $\sigma$ on $[0,1)$ with the property that for each $k\in\N$, 
$$\int_{[0,1)}e^{2\pi in_kx }\text{d}\sigma(x)=\frac{q_k-1}{q_k}.$$
In addition, for any $a\in \Z\setminus \Omega((n_k),(q_k))$, 
$\int_{[0,1)}e^{2\pi iax }\text{d}\sigma(x)=0.$  
\end{lem}
\begin{proof}
    Let $m$ denote the Haar measure on $\mathbb{S}^1$.
We consider the modified Fej\'er kernels 
evaluated at frequencies coming from the 
sequence $(n_j)$,
$$P_j(z):=\sum_{|k|< q_j}\Big(1-\frac{|k|}{q_j}\Big)z^{kn_j}.$$
Observe that each polynomial $P_j:\mathbb S^1\rightarrow \mathbb C$ is a real-valued non-negative function.
The polynomials $(P_j)_{j\in \N}$ are dissociated, in the sense that for each $N\in \N$, the powers of $z$ appearing in the polynomial expansion of $\prod_{j=1}^NP_j(z)$ are pairwise distinct.
Indeed, observe that 
\begin{equation}\label{product of kernels}
\prod_{j=1}^NP_j(z)=\prod_{j=1}^N\left( \sum_{|k| < q_j}\Big(1-\frac{|k|}{q_j}\Big)z^{kn_j} \right)=\sum_{\substack{|c_j| < q_j  \\ j = 1,\ldots,N}}\left(\prod_{j=1}^N\Big(1-\frac{|c_j|}{q_j} \Big)z^{c_jn_j}\right).   
\end{equation}
Therefore, the relevant powers of $z$ are of the form $z^{\sum_{j=1}^N c_jn_j}$. If two such powers are equal, there must be distinct tuples $(c_j)_{j=1}^N$, $(d_j)_{j=1}^N$ with $c_k,d_k\in \{-q_k,\ldots,q_k\}$ for all $k=1,\ldots,N$ such that 
$$\sum_{j=1}^Nc_jn_j = \sum_{j=1}^N d_jn_j,$$
contradicting the choice of the sequences $(n_k)_{k\in\N}$, $(q_k)_{k\in \N}$. In 
particular, the constant term of 
$\prod_{j=1}^NP_j(z)$ is $1$ and this in turn implies that the (non-negative) Borel measure $\sigma_N$ defined via 
$$d \sigma_N=\prod_{j=1}^NP_j(z)\ dm$$
is a probability measure, since 
$\int_{\mathbb{S}^1}\prod_{j=1}^NP_j(z)\ dm(z)=1$. 

Let $a=\sum_{j=1}^N c_jn_j$ such that $c_j\in\{-(q_{j}-1),\cdots,0,\cdots, q_j-1\}$. By orthogonality and \eqref{product of kernels}, the Fourier coefficient of 
$\sigma_N$ at $a$ is given by 
$$\widehat{\sigma_N}(a)=\int_{\mathbb{S}^1}z^{-a}\prod_{j=1}^N P_j(z)\ dm(z)=\prod_{j=1}^N\Big(1-\frac{|c_j|}{q_j}\Big).$$

If $a$ does not 
admit such a representation, it follows that 
$\widehat{\sigma_N}(a)=0$. Consider the 
generalized IP-set generated $\Omega((n_j),(q_j))$.
It follows that any weak* accumulation point $\sigma$ of $(\sigma_n)_{n\in\N}$ -- such points exist by compactness in the weak* topology -- will satisfy 
\begin{equation}\label{fourier coefficients on IP set}
\widehat{\sigma}(a)=\prod_{j=1}^N(1-\frac{|c_j|}{q_j}),\ \text{if}\ a\in \Omega((n_j),(q_j))\ \text{and}\ a=\sum_{j=1}^N c_jn_j,    
\end{equation}
and $\widehat{\sigma}(a)=0$ if 
$a\notin \Omega((n_j),(q_j))$. Identifying 
$\mathbb{S}^1$ with $[0,1)$, this 
implies that 
$$\int_{[0,1)} e^{2\pi iax}\ d\sigma(x)=0,\ \text{for any}\ a\notin \Omega((n_j),(q_j)).$$
Finally, for any $k\in \N$, we see that 
$\widehat{\sigma}(n_k)=1-\dfrac{1}{q_k}$, by 
considering  $c_j=1$ if $j=k$ and $0$ otherwise. 
\end{proof}

We are now in position to show the main result of this section.

\begin{proof}[Proof of Proposition \ref{0.lem:Non-whirly}]
Let $T\in\mathscr A$ be a rigid and weak mixing transformation, and suppose $(m_k)_{k\in\N}$ is a rigidity sequence for $T$. Since $T$ is weak mixing (and, in particular, aperiodic), we can assume without loss of generality that $(m_k)$ is a strictly increasing sequence of natural numbers. Let $A\in \mathcal{B}([0,1])$ be a set with $\mu(A)\in (0,1)$ and let $(q_k)_{k\in\N}$ be an increasing sequence in $\N$. We set $A_0:= A$, $n_0=1$, $q_0=1$, and we will construct inductively a sequence of integers $(n_k)_{k\in\N}$ and a sequence of nested measurable sets $(A_k)_{k\in\N}$. 

Fix $r\in\N$ and suppose $(n_i)_{i=0}^{r-1}$ and $(A_i)_{i=0}^{r-1}$ have been defined. Since $T$ is rigid along $(m_k)_{k\in\N}$, we can find $k_r\in \N$ such that 
$$m_{k_r}\geq \sum_{j=0}^{r-1} q_jn_j \quad \text{and}\quad \mu(T^{-m_{k_r}}A_{r-1}\triangle A_{r-1})<\varepsilon_r:=q_r^{-2}\mu(A_0)/2^{r+2}.$$ We then define 
$$n_{r}=m_{k_r} \quad \text{and}\quad A_{r}=\bigcap_{j=-q_r}^{q_r} T^{-jn_{r}}A_{r-1}.$$
In particular, note that
\begin{equation}\label{iterative A_r}
A_r=\bigcap_{|c_j|\leq q_j,\ 1\leq j \leq r} T^{-\sum_{j=1}^r c_jn_j}A_0.    
\end{equation}
Now, we define $A_{\infty}=\bigcap_{k=1}^{\infty}A_k$. First, notice that $\mu(A_\infty)>0$. In fact, since $(A_r)_{r\in\N}$ is a nested sequence and 
$$\mu(A_{r-1}\setminus A_{r})\leq \sum_{j=-q_r}^{q_r}\mu(A_{r-1}\triangle T^{-jn_{r}}A_{r-1})  \leq 2\sum_{j=1}^{q_{r}} j\mu(A_{r-1} \triangle T^{-n_{r}}A_{r-1})<2^{-r-1}\mu(A_0),$$
it follows that $$\mu(A_{\infty})\geq \mu(A_0)-\sum_{r=1}^{\infty}2^{-r-1}\mu(A_0)=\mu(A_0)/2>0.$$ 


We are now in position to turn to the construction of a spectral measure that gives rise to our transformation $S\in \mathscr A$.

By choosing $n_{r+1}$ large enough depending on $n_1,\ldots,n_r$ and $q_1,\ldots,q_r$ if necessary,  we can assume that for any eventually vanishing and different sequences $(c_j)_{j\in\N}$ and $(d_j)_{j\in\N}$ with $c_k,d_k\in \{-q_k,\ldots,q_k\}$ for each $k\in \N$  one has that
   $$
\sum_{j\in\N}c_jn_j\neq \sum_{j\in\N}d_jn_j.
    $$
Hence, applying Lemma \ref{fourier-analytic lemma}, we find a Borel probability measure $\sigma$ on $[0,1)$ such that for any $a\in\N\setminus\Omega((n_k),(q_k))$ one has 
\begin{equation}\label{3.eq:MixingTimes}
\int_{[0,1)}e^{2\pi iax }\text{d}\sigma(x)=0
\end{equation}
and for each $k\in\N$, 
\begin{equation}\label{3.eq:rigidTimes}
\int_{[0,1)}e^{2\pi in_kx }\text{d}\sigma(x)=\frac{q_k-1}{q_k}.
\end{equation}
By picking the sequence $(n_k)_{k\in\N}$ to increase fast enough, we will also assume without loss of generality that $\N\setminus \Omega((n_k),(q_k))$ contains arbitrarily long intervals.

Let $(\R^{\Z},\mathcal{B}(\R^{\Z}),S,\gamma)$ be the Gaussian system associated with $\sigma$. Note that by condition G.1 above, formula \eqref{3.eq:MixingTimes}, and the fact that  $\N\setminus \Omega((n_k),(q_k))$ contains arbitrarily long intervals, we have that $S$ is mixing along some sequence taking values in $\N\setminus \Omega((n_k),(q_k))$  and, so, it is weak mixing. By condition G.2 and formula \eqref{3.eq:rigidTimes}, we see that $S$ is rigid along $(n_k)_{k\in\N}$. It follows that $T\times S$ is weak  mixing  rigid along $(n_k)_{k\in\N}$. 

To conclude the proof, we need to show that 
$T\times S$ is not sequentially whirly. To this end, assume for contradiction that $T\times S$ is sequentially whirly along the sequence $(w_k)_{k\in\N}$ in $\Z$. Let 
$$B=X_0^{-1}((0,\infty)).$$
Recall that, by construction, for each $n\notin \Omega((n_k),(q_k))$ we have that $\widehat{\sigma}(n)=\mathbbm{E}_{\gamma}(X_nX_0)=0.$
In particular, this implies that the Gaussian random variables $X_0$ and $X_n$ are independent. Hence, since $\gamma(B)=1/2$, for each $n\notin \Omega((n_k),(q_k))$ it holds that 
$$\mu\otimes\gamma([0,1]\times B\cap (T\times S)^{-n}([0,1]\times B))=\frac{1}{4}.$$
 Thus, since $(w_k)_{k\in\N}$ is a rigidity sequence for $T\times S$,
there must be an $m\in\N$ with the property that for every $k\geq m$, $w_k\in\Omega((n_k),(q_k))$. However, by the definition of $A_\infty$, this implies that 
$$
\mu\otimes \gamma(\bigcup_{k\geq m}(T\times S)^{-w_k}(A_\infty\times \R^\Z))\leq \mu\otimes \gamma(A_0\times \R^\Z)<1. 
$$
So, since $\mu(A_\infty)>0$, it follows that $(T\times S)$ cannot be whirly along $(w_k)_{k\in\N}$. We are done. 
\end{proof}
\section{Every whirly transformation is sequentially whirly}\label{WhirlyEquivSW}
In this section, we prove Theorem \ref{0.thm:WrlyIFFSeqWrly}, establishing the equivalence between whirliness and sequential whirliness. We initially asked ChatGPT-6 Astra whether these notions are equivalent in the setting of transformations $T\in\mathscr A$, obtaining an affirmative answer and a proof, which we record as Corollary \ref{whirly is sequential for T} below. Here, we present a revised exposition of the argument extended to near-actions, obtaining that any countable collection of whirly $G$-near actions are sequentially whirly along a common sequence. For the rest of this section, let $G$ be a Polish group with dense and countable subset $\Gamma$, and let $(X,\mathcal X,\mu)$ be a non-atomic standard Borel space with probability measure $\mu$. We will also consider a whirly near-action $(T_g)_{g\in G}$ on $(X,\mathcal{X},\mu)$. 

The key ingredient in the proof is the following 
lemma, which identifies sets of equal measure 
through a measure-preserving bijection.

\begin{lem} \label{matching}Let $U$ be an open neighbourhood of the identity $e$, and  let $A,B\in \mathcal{X}$ be such that  $\mu(A)=\mu(B)>0$. Then, there is a collection $(C_g)_{g\in \Gamma\cap U}$ of disjoint subsets of $A$ such that $(T_{g}C_g)_{g\in \Gamma\cap U}$ are disjoint subsets of $B$, and
$$\mu\Big(A\setminus \cup_{g\in \Gamma\cap U}C_g\Big)=\mu\Big(B\setminus \cup_{g\in \Gamma\cap U}T_{g}C_g\Big)=0.$$
Consequently, the map $\Phi$, defined almost everywhere on $A$ by
$\Phi(x)=T_gx\text{ if }x\in C_g$
is a measure-preserving bijection from $A$ onto $B$ modulo null sets.

\end{lem}
\begin{proof} First, let $(g_i)_{i\in \N}$ be a enumeration of the set $\Gamma\cap U$. We will define the sequence $(C_i)_{i\in\N}$ inductively. We begin by considering $C_1:=A\cap T_{g_1^{-1}}B$. If $C_1,\cdots,C_k$ are defined for some $k\in\N$, we can consider 
    $$C_{k+1}:=\Big(A\setminus \cup_{i=1}^k C_{i}\Big) \cap T_{g_{k+1}^{-1}}\Big( B\setminus \cup_{i=1}^k T_{g_i}C_i\Big).$$
   Notice that by construction $(C_i)_{i\in\N}$ and $(T_{g_i}C_i)_{i\in\N}$ are collections composed by disjoint sets. In addition, if $A'=A\setminus \cup_{i\in\N}C_i$ and $B'=B\setminus \cup_{i\in\N}T_{g_i}C_i$, it is easy to see that 
   $$\mu\Big(A'\cap T_{g_i^{-1}}B'\Big)=0 $$
   for every $i\in\N$. Since $(T_{g})_{g\in \Gamma\cap U}$ is whirly by the continuity of $g\mapsto T_g$ and the density of $\Gamma$, this shows that $\mu(A')=0$ or $\mu(B')=0$. The conclusion follows by noticing that $\mu(A')=\mu(B').$
\end{proof}
The next result gives a quantitative form of property \eqref{0.eq:MainEquation}. It plays a key role in our proof of Theorem \ref{0.thm:WrlyIFFSeqWrly}.
\begin{prop}\label{continuity}
    Let $U$ be an open neighbourhood of the identity $e$, let $(g_k)_{k\in\N}$ be an enumeration of $\Gamma\cap U$ and let $E\in \mathcal{X}$ with positive measure. Then, for every $\varepsilon>0$ there is $N\in\N$ such that for any measurable set $E'\subseteq E$,
    \begin{equation*}
        \mu \Big(\bigcup_{i=1}^N T_{g_i^{-1}}(E\setminus E') \Big)>1-\varepsilon-q\mu(E'),
    \end{equation*}
    where $q$ is the least natural number with $1\leq q\mu(E)$.
\end{prop}

\begin{proof}
   For simplicity, we first assume that $\mu(E)=1/q$ for some $q\in \N$. Let $(I_j)_{j=1}^{q}$ be the partition given by $I_j=\Big[\frac{j-1}{q},\frac{j}{q}\Big).$ Since $\mu(I_j)=\mu(E)$, we can apply Lemma \ref{matching} to $A=I_j$ and $B=E$. We denote by $(C_{i,j})_{i\in \N}$ the sequence of disjoint subsets of $I_j$ given by the lemma, with the respective map $\Phi_j$. Since each collection $(C_{i,j})_{i\in\N}$ is a cover of $I_j$ up to null sets, we can find $N\in\N$ large enough such that
   $$\mu\Big(\bigcup_{\substack{1\le i\le N\\1\le j\le q}} C_{i,j}\Big)>1-\varepsilon.$$
For convenience, we define the map $\Phi:[0,1) \to E$, where $\Phi(x)=\Phi_j(x)$ when $x\in I_j$. Note that
\begin{align*}
    \bigcup_{\substack{1\le i\le N\\1\le j\le q}} C_{i,j}\setminus \Phi^{-1}(E')&=\bigcup_{\substack{1\le i\le N\\1\le j\le q}} C_{i,j} \cap T_{g_i^{-1}} (E\setminus E')\subseteq \bigcup_{i=1}^{N} T_{g_i^{-1}}(E\setminus E').
\end{align*}
By noticing that $\mu(\Phi^{-1}E')=\sum_{j=1}^{q}\mu(\Phi_j^{-1}E')=q\mu(E')$, we conclude that
$$\mu\Big(\bigcup_{i=1}^{N} T_{g_i^{-1}}(E\setminus E')\Big)\geq \mu(\bigcup_{\substack{1\le i\le N\\1\le j\le q}} C_{i,j}\setminus \Phi^{-1}(E'))>1-\varepsilon-q\mu(E').$$
Finally, when $\mu(E)^{-1}$ is not an integer, let $q$ be the least natural number with $q\mu(E)>1$ and 
 choose $\Tilde{E}\subseteq E$ and $q\in\N$ such that $\mu(\Tilde{E})=1/q$. We are done.  
\end{proof}
We are now in a position to prove the equivalence between being whirly and sequentially whirly. 

\begin{thm}\label{4.thm:WhrlyIFFSeqWhrly} Let $G$ be a Polish group and $\Gamma$ be a countable and dense subset of $G$. For any $j\in \N$, let $(T^{(j)}_g)_{g\in G}$ be a $G$-near action. The following statements are equivalent:
\begin{enumerate}[(i)]
    \item $(T^{(j)}_g)_{g\in G}$ is whirly for every $j\in\N$.
    \item There exists a sequence $(g_k)_{k\in\N}$ in $\Gamma$ such that, for every $j\in\N$, $(T^{(j)}_g)_{g\in G}$ is sequentially whirly along $(g_k)_{k\in\N}$. 
\end{enumerate}\label{common_sequence_whirly_implies_seq}

\end{thm}

\begin{proof}
Note that (ii)$\implies$(i) is trivial. Thus, all that needs to be shown is that (i)$\implies$(ii).

For every $m\in\N$, let $U_m=B(e,1/m)$, $\mathcal{P}_m=\{D_1,\cdots,D_{2^m}\}$, where 
    $D_i=[\frac{i-1}{2^m},\frac{i}{2^m})$, and let $\varepsilon_m=2^{-m}$.
We will construct the sequence $(g_k)_{k\in \N}$ inductively. 

Let $m\in \N$ and $D\in \mathcal{P}_m$. Using Proposition \ref{continuity} with $U=U_m$, $E=D$, $\varepsilon=\varepsilon_m$ and for the near-actions $(T^{(j)}_g)_{g\in G}$ for $j\in \{1,\cdots,m\}$, we can find a finite set $F_m(D)\subseteq \Gamma \cap U_m$ such that for every measurable $D'\subset D$ and $j\in \{1,\cdots,m\}$,
 \begin{equation}
        \mu \Big(\bigcup_{g\in F_m(D)} T_{g^{-1}}^{(j)}(D\setminus D') \Big)>1-\varepsilon_m-2^m\mu(D').\label{eq:continuity}
    \end{equation}
Applying the same procedure for each $D\in \mathcal{P}_m$, we define $$F_m=\bigcup_{D\in \mathcal{P}_m} F_m(D).$$ 
If $s_m=\sum_{i=1}^m |F_i|$, we define $(g_{k})_{k\in\N}\subseteq \Gamma$ such that $F_m=(g_{k})_{k=s_{m-1}+1}^{s_{m}}$.  With this enumeration, clearly $g_k\to e$, since $F_m\subseteq U_m$. 

We claim that for every $j\in\N$, $(T^{(j)}_g)_{g\in G}$ is sequentially whirly along $(g_k)_{k\in\N}$. Indeed, let $j,k\in \N$ and let  $A\in \mathcal{X}$ be such that $\mu(A)>0$. For every $\varepsilon>0$, we can choose $m\in \N$ large enough such that $m>k,j$, $\varepsilon_m<\varepsilon/2$ and there is $D\in \mathcal{P}_m$ such that 
$$\mu(D\setminus A)\leq \frac{\varepsilon}{2}\mu(D).$$
Notice that this is possible because the 
partitions $(\mathcal{P}_m)_{m\in\N}$ are refining and generate the Borel $\sigma$-algebra. Using \eqref{eq:continuity} we obtain that 
$$ \mu\Big(\bigcup_{g\in F_m} T_{g^{-1}}^{(j)}A \Big)\geq   \mu\Big(\bigcup_{g\in F_m} T_{g^{-1}}^{(j)}(D\setminus (D\setminus A)) \Big)\geq 1-\varepsilon_m-2^m\mu(D\setminus A)\geq 1-\epsilon.$$
Since this works for every $\varepsilon>0$, it follows that 
$ \mu\Big(\bigcup_{i=k}^{\infty} T_{g_i^{-1}}^{(j)}A \Big)=1.$
Hence, $(T_g^{(j)})_{g\in G}$ is sequentially whirly along $(g_k)_{k\in\N}$.
\end{proof}
As a direct consequence, we can recover the equivalence in the context of near-actions generated by a single transformation.
\begin{cor}\label{whirly is sequential for T}
    Let $T\in \mathscr A$. The transformation $T$ is whirly if and only if $T$ is sequentially whirly.
\end{cor}

\section{Product of whirly near-actions is whirly}\label{section:Product_is_whirly}

Our goal in this section is to prove Theorem \ref{0.thm:WhirlyOfAllOrders}. In light of Theorem \ref{4.thm:WhrlyIFFSeqWhrly}, all that we need to show is that the product of whirly near-actions is itself whirly. We start with a helpful observation.

\begin{lem}\label{lem:InverseTimeSweepingOut}
    Let $G$ be a Polish group, let $(T_g)_{g\in G}$ be a near action of $G$ on  $(X,\mathcal X,\mu)$, and let $(g_k)_{k\in\N}$ be  a sequence in $G$. Suppose that for any $A\in\mathcal X$ with $\mu(A)>0$,
    \begin{equation}\label{eq:SweepingOutTail.1}
    \mu(\bigcap_{m\in\N}\bigcup_{k\geq m}T_{g_k^{-1}}A)=1.
    \end{equation}
    Then, for every $A\in\mathcal X$ with $\mu(A)>0$, $\mu(\bigcap_{m\in\N}\bigcup_{k\geq m}T_{g_k}A)=1$.
\end{lem}
\begin{proof}
    Simply note that \eqref{eq:SweepingOutTail.1} means that for any $m\in \N$ and $A,B\in\mathcal X$ with $\mu(A),\mu(B)>0$ there is a $k\geq m$ such that 
$\mu(B\cap T_{g_k}A)=\mu(T_{g_k^{-1}}B\cap A)>0$.
\end{proof}
\begin{thm}\label{productiswhirly}
Let $G$ be a Polish group, let $\ell\in\N$,  let $(T^{(1)}_g)_{g\in G}$,...,$(T^{(\ell)}_g)_{g\in G}$ be  near actions of $G$ on  $(X,\mathcal X,\mu)$, and let $(g_k)_{k\in\N}$ in $G$  be such that for each $j\in\{1,...,\ell\}$, $(T^{(j)}_{g_k})_{k\in\N}$ is sequentially whirly. Then, for any  $A\in\bigotimes_{j=1}^\ell \mathcal X$ with $\mu^{\otimes\ell}(A)>0$, 
    \begin{equation}\label{eq:SweepingOutOfHigherOrder}
\lim_{m\rightarrow\infty}\mu^{\otimes \ell}(\bigcup_{m<k_1<\cdots<k_\ell}\prod_{j=1}^\ell T^{(j)}_{(g_{k_\ell}\cdots g_{k_1})^{-1}}A)=1.
    \end{equation}
    In particular, $(T_g^{(1)}\times\cdots \times T_g^{(\ell)})_{g\in G}$ is whirly.
\end{thm}
\begin{proof}
The proof is by induction on $\ell\in\N$. When $\ell=1$, the result follows from the definition of sequentially whirly.  For $\ell\in\N$, set $\nu:=\mu^{\otimes \ell}$, $S:=T^{(1)}\times\cdots \times T^{(\ell)}$, $T:=T^{(\ell+1)}$, and suppose that \eqref{eq:SweepingOutOfHigherOrder} holds for any $C\in\bigotimes_{j=1}^\ell \mathcal X$ with $\nu(C)>0$. 

Let  $Y,Z\in\bigotimes_{j=1}^{\ell+1}\mathcal X$ with $\mu^{\otimes(\ell+1)}(Y),\mu^{\otimes(\ell+1)}(Z)>0$ and let $A,B\in\mathcal X$, $C,D\in  \bigotimes_{j=1}^{\ell}\mathcal X$ be sets of positive measure such that \begin{align}
    &\mu^{\otimes(\ell+1)}\Big(Y\cap (A\times C)\Big)>\frac{5}{6}\mu(A)\nu(C), \text{ and } \mu^{\otimes(\ell+1)}\Big(Z\cap (B\times D)\Big)>\frac{5}{6}\mu(B)\nu(D).\label{approx}
\end{align}

For each $y\in X^\ell$, let $Y_y:=\{x\in X:(x,y)\in Y\}$ denote the fiber of $Y$ over $y$. From \eqref{approx} and Fubini's theorem, we can see that the set
$$
C':=\Big\{y\in X^\ell\cap C \,|\,\mu(Y_y\cap A)>\frac{2\mu(A)}{3}\Big\}
$$ 
has positive measure. Therefore, the inductive hypothesis implies that for every $m\in\N$, we can find a collection of  sets $\mathcal{C}_m:=\{C'_{m,k_1,...,k_\ell}\subseteq X^\ell:\  m<k_1<\cdots<k_\ell\}$ such that $\mathcal{C}_m$  is a measurable partition of $D$ with the property that for every $k_1<\cdots<k_\ell$, $C'_{m,k_1,...,k_\ell}\subseteq D\cap S_{(g_{k_\ell}\cdots g_{k_1})^{-1}}C'.$

It follows that
\begin{equation*}
    \begin{split}
       &\mu\otimes \nu\Big((A\times D)\cap \bigcup_{m<k_1<\cdots<k_\ell}(T\times S)_{(g_{k_\ell}\cdots g_{k_1})^{-1}}
(Y\cap A\times C)\Big)\\
&\geq \mu\otimes \nu\Big((A\times D)\cap \bigcup_{m<k_1<\cdots<k_\ell}(T\times S)_{(g_{k_\ell}\cdots g_{k_1})^{-1}}
(Y\cap A\times C')\Big)\\ 
&\geq \mu\otimes \nu\Big(\bigcup_{m<k_1<\cdots<k_\ell}(T\times S)_{(g_{k_\ell}\cdots g_{k_1})^{-1}}
Y\cap (A\cap T
_{(g_{k_\ell}\cdots g_{k_1})^{-1}} A\times C'_{m,k_1,...,k_\ell})\Big)\\
&=\sum_{m<k_1<\cdots<k_\ell}\int\mathbbm 1_{C_{m,k_1,...,k_\ell}'}(y)\int \mathbbm 1_{(T\times S)_{(g_{k_\ell}\cdots g_{k_1})^{-1}}Y}(x,y)\mathbbm 1_{A\cap T_{(g_{k_\ell}\cdots g_{k_1})^{-1}}A}(x) 
\text{d}\mu(x)\text{d}\nu(y).
    \end{split}
\end{equation*}
Since $T_{g_k}\to T_e=\operatorname{Id}$, we can choose $m\in\N$ such that  for any $k>m$, $\mu(A\triangle T_{g_k^{-1}}A)<\frac{1}{6\ell}\mu(A)\nu(D)$. Hence, denoting $g_{k_1,\cdots,k_\ell}:=(g_{k_\ell}\cdots g_{k_1})^{-1}$ we have that 
\begingroup
\allowdisplaybreaks
\begin{multline*}
\sum_{m<k_1<\cdots<k_\ell}\int\mathbbm 1_{C_{m,k_1,...,k_\ell}'}(y)\int \mathbbm 1_{(T\times S)_{g_{k_1,\cdots,k_\ell}}Y}(x,y)\mathbbm 1_{A\cap T_{g_{k_1,\cdots,k_\ell}}A}(x) 
\text{d}\mu(x)\text{d}\nu(y)\\
>\sum_{m<k_1<\cdots<k_\ell}\int\mathbbm 1_{C_{m,k_1,...,k_\ell}'}(y)\int \mathbbm 1_{(T\times S)_{g_{k_1,\cdots,k_\ell}}Y}(x,y)\mathbbm 1_{ T_{g_{k_1,\cdots,k_\ell}}A}(x) 
\text{d}\mu(x)\text{d}\nu(y)-\frac{1}{6}\mu(A)\nu(D). 
\end{multline*}
\endgroup
The latter sum equals 
$$\sum_{m<k_1<\cdots<k_\ell}\int\mathbbm 1_{C_{m,k_1,...,k_\ell}'}(y)\mathbbm 1_{S_{g_{k_1,\cdots,k_\ell}}C'}(y)\int \mathbbm 1_{(T\times S)_{g_{k_1,\cdots,k_\ell}}Y}(x,y)\mathbbm 1_{ T_{g_{k_1,\cdots,k_\ell}}A}(x) 
\text{d}\mu(x)\text{d}\nu(y)$$
and thus the former is at least
$$\sum_{m<k_1<\cdots<k_\ell}\int\mathbbm 1_{C_{m,k_1,...,k_\ell}'}(y)(1-\frac{2}{6})\mu(A)
\text{d}\nu(y)-\frac{1}{6}\mu(A)\nu(D)
=\frac{1}{2}\mu(A)\nu(D).$$
We conclude that \begin{align}
    \mu\otimes \nu\Big((A\times D)\cap \bigcup_{m<k_1<\cdots<k_\ell}(T\times S)_{(g_{k_\ell}\cdots g_{k_1})^{-1}}
(Y\cap A\times C)\Big)>\frac{1}{2}\mu(A)\nu(D).\label{Thm5.2:half_1}
\end{align}
Invoking Lemma \ref{lem:InverseTimeSweepingOut}, exchanging the roles of $A$ and $C$ in the previous argument, and replacing $A$ with $B$ and $C$ with $D$, one sees that 
for $m\in\N$ sufficiently large,  
\begin{equation}
    \mu\otimes \nu \Big((A\times D)\cap \bigcup_{k>m}(T\times S)_{g_k}(Z\cap B\times D)\Big)>\frac{1}{2}\mu(A)\nu(D). \label{Thm5.2:half_2}
\end{equation}
Let $M\in \N$ such that $$\mu\otimes \nu \Big((A\times D)\cap \bigcup_{k=m+1}^M(T\times S)_{g_k}(Z\cap B\times D)\Big)>\frac{1}{2}\mu(A)\nu(D).$$
By applying \eqref{Thm5.2:half_1} with $L>M$ instead of $m$, we obtain that for some $m<k_0\leq L<k_1<\cdots<k_\ell$, 
\begin{equation}
    \mu^{\otimes(\ell+1)}\Big(Z\cap (T\times S)_{(g_{k_\ell}\cdots g_{k_0})^{-1}}Y\Big)=\mu^{\otimes(\ell+1)}\Big((T\times S)_{g_{k_0}}Z\cap (T\times S)_{(g_{k_\ell}\cdots g_{k_1})^{-1}}Y\Big)>0.\label{Thm:5.2:final}
\end{equation}
In addition, if $U$ is an open neighbourhood of $e$, we can assume that $g_{k_\ell}\cdots g_{k_0}\in U$ by taking $m$ and $L=L(m)$ large enough. This shows that $T\times S$ is whirly.
\end{proof}
\begin{cor}
    Let $G$ be a Polish group and let $(T_g)_{g\in G}$ and $(S_g)_{g\in G}$ be whirly near-actions of $G$ on $(X,\mathcal{X},\mu)$. Then $(T\times S)_{g\in G}$ is whirly.
\end{cor}
\begin{proof}
    Let $\Gamma$ be a dense countable subgroup. By Theorem \ref{common_sequence_whirly_implies_seq}, the near-actions $(S_g)_{g\in G}$ and $(T_g)_{g\in G}$ are sequentially whirly along a common subsequence $(g_k)_{k\in\N}\subseteq \Gamma$. We conclude by Theorem \ref{productiswhirly}.
\end{proof}
Finally, we show that sequentially whirly of all orders can be extended to the countable product.
\begin{prop}
      Let $G$ be a Polish group, let $\Gamma$ be a dense countable subgroup of $G$, and let $(T^{(i)}_g)_{g\in G}$ be a whirly $G$-near action for every $i\in\N$. Then  the  infinite product system 
     $$
\Big(\prod_{j=1}^\infty X,\bigotimes_{j=1}^\infty\mathcal X, \bigotimes_{j=1}^\infty\mu,(\prod_{i=1}^\infty T^{(i)}_g)_{g\in G}\Big)
     $$
     is whirly. 
\end{prop}
\begin{proof}
    For simplicity, we denote $X^\infty=\prod_{j=1}^\infty X$ and $\mu^\infty=\otimes_{j=1}^\infty \mu$. Also, by Theorems \ref{common_sequence_whirly_implies_seq} and \ref{productiswhirly}, for every $\ell\in\N$, $(\prod_{j=1}^\ell T^{(j)}_g)_{g\in G}$ is whirly.
    
    Let $U$ be a neighbourhood of the identity $e$, and let $A,B\in X^\infty$ be measurable sets with positive measure. For any $m\in \N$ large enough, we can find $C_A,C_B\in \mathcal{X}^m$ with positive measure such that $U_A=C_A\times X^\infty$ and $U_B=C_B\times X^\infty$ satisfy
     $$\mu^\infty(U_A \cap  A)>\dfrac{3}{4}\mu^\infty (U_A) \text{ and }\mu^\infty(U_B \cap  B)>\dfrac{3}{4}\mu^\infty (U_B).$$
     Let's define 
     $$\Tilde{A}=\{x\in X^m: \mu^\infty(A_x)>3/4\}\text{ and }\Tilde{B}=\{x\in X^m:\ \mu^\infty(B_x)>3/4\},$$
     where $A_x$ and $B_x$ denote the fibers of $A$ and $B$ over $x$, respectively. By Fubini's theorem (and our choice of $m$), $\Tilde{A}$ and $\Tilde{B}$ are measurable with positive measure. Set $\mu^m:=\bigotimes_{j=1}^m\mu$. 
     Since $T^m:=\prod_{j=1}^mT^{(j)}$ is whirly, we can find $g\in U$ such that $$\mu^m\Big(\Tilde{A}\cap T^m_{g^{-1}} \Tilde{B} \Big)>0.$$

    Let $x\in \Tilde{A}\cap T^m_{g^{-1}} \Tilde{B}$. Then $\mu^\infty(A_x)>3/4$, $\mu^\infty(B_{T_{g}^mx})>3/4$ and, so, 
    $$\mu^\infty \Big(A_x\cap (\prod_{j>m}T^{(j)}_{g^{-1}}) B_{T_{g}^mx} \Big)>\frac{1}{2}.$$
By an application of Fubini's theorem the proof is complete, since
\begin{align*}
    &\mu^\infty\Big(A\cap (\prod_{j=1}^\infty T^{(j)}_{g^{-1}}) B\Big)=\int_{X^m}\mu^\infty\Big(A_x\cap \Big((\prod_{j=1}^\infty T^{(j)}_{g^{-1}})B\Big)_x \Big)d\mu^m(x)\geq \\
    & \int_{\Tilde{A}\cap T^m_{g^{-1}} \Tilde{B}}\mu^\infty \Big(A_x\cap (\prod_{j>m}T^{(j)}_{g^{-1}}) B_{T_{g}^mx}\Big)d\mu^m(x) >\frac{1}{2}\bigotimes_{j=1}^m \mu\Big(\Tilde{A}\cap T^m_{g^{-1}} \Tilde{B} \Big)>0.
\end{align*}
     \end{proof}

\bibliography{Bib.bib}
\bibliographystyle{amsplain}
\end{document}